\documentclass[12pt]{amsart}

\usepackage{appendix}
 \usepackage{graphicx}
 \usepackage[color=lightgray, textsize=tiny,textwidth=4cm]{todonotes}
\usepackage{amsmath}
\usepackage{amsthm}
\usepackage{amssymb}
\usepackage{soul}
\usepackage{caption}
\usepackage{placeins}
\usepackage[curve]{xypic}
\usepackage{cite}
\usepackage{enumitem}
\usepackage{color}
\usepackage{url}
\usepackage{tikz}
\usepackage{tikz-cd}
\usepackage{hyperref} 
\usepackage{verbatim}
\usetikzlibrary{calc,arrows.meta,decorations.markings,backgrounds}

\definecolor{sea}{HTML}{80BDCF}
\definecolor{sand}{HTML}{E9B875}
\definecolor{ink}{HTML}{192F42}
\definecolor{period}{HTML}{00776D}
\definecolor{rim}{HTML}{203541}

\setlist{itemsep=4pt, topsep=4pt}

\makeatletter

\def\chapter{%
  \if@openright\cleardoublepage\else\clearpage\fi
  \thispagestyle{plain}\global\@topnum\z@
  \@afterindenttrue \secdef\@chapter\@schapter}

\def\@chapter[#1]#2{\refstepcounter{chapter}%
  \ifnum\c@secnumdepth<\z@ \let\@secnumber\@empty
  \else \let\@secnumber\thechapter \fi
  \typeout{\chaptername\space\@secnumber}%
  \def\@toclevel{0}%
  \ifx\chaptername\appendixname \@tocwriteb\tocappendix{chapter}{#2}%
  \else \@tocwriteb\tocchapter{chapter}{#2}\fi
  \chaptermark{#1}%
  \addtocontents{lof}{\protect\addvspace{10\p@}}%
  \addtocontents{lot}{\protect\addvspace{10\p@}}%
  \@makechapterhead{#2}\@afterheading}
\def\@schapter#1{\typeout{#1}%
  \let\@secnumber\@empty
  \def\@toclevel{0}%
  \ifx\chaptername\appendixname \@tocwriteb\tocappendix{chapter}{#1}%
  \else \@tocwriteb\tocchapter{chapter}{#1}\fi
  \chaptermark{#1}%
  \addtocontents{lof}{\protect\addvspace{10\p@}}%
  \addtocontents{lot}{\protect\addvspace{10\p@}}%
  \@makeschapterhead{#1}\@afterheading}
\newcommand\chaptername{Chapter}

\def\@makechapterhead#1{\global\topskip 7.5pc\relax
  \begingroup
  \fontsize{\@xivpt}{18}\bfseries\centering
    \ifnum\c@secnumdepth>\m@ne
      \leavevmode \hskip-\leftskip
      \rlap{\vbox to\z@{\vss
          \centerline{\normalsize\mdseries
              \uppercase\@xp{\chaptername}\enspace\thechapter}
          \vskip 3pc}}\hskip\leftskip\fi
     #1\par \endgroup
  \skip@34\p@ \advance\skip@-\normalbaselineskip
  \vskip\skip@ }
\def\@makeschapterhead#1{\global\topskip 7.5pc\relax
  \begingroup
  \fontsize{\@xivpt}{18}\bfseries\centering
  #1\par \endgroup
  \skip@34\p@ \advance\skip@-\normalbaselineskip
  \vskip\skip@ }

\newcounter{chapter}

\newif\if@openright

\makeatother

\makeatletter
\def\@cite#1#2{{\m@th\upshape\bfseries%
[{#1\if@tempswa{\m@th\upshape\mdseries, #2}\fi}]}}
\makeatother

\theoremstyle{plain}
\newtheorem{thm}{Theorem}[section]

\newtheorem{cor}[thm]{Corollary}

\newtheorem{prop}[thm]{Proposition}
\newtheorem{lem}[thm]{Lemma}

\theoremstyle{definition}
\newtheorem{defn}[thm]{Definition}

\theoremstyle{remark}
\newtheorem{rem}[thm]{Remark}

\numberwithin{equation}{subsection}
\newcommand{\nc}{\newcommand}
\newcommand{\rnc}{\renewcommand}
\newcommand{\e}{\varepsilon}

\nc\bA{\mathbb{A}}
\nc\bB{\mathbb{B}}
\nc\bC{\mathbb{C}}
\nc\bD{\mathbb{D}}
\nc\bE{\mathbb{E}}
\nc\bF{\mathbb{F}}
\nc\bG{\mathbb{G}}
\nc\bH{\mathbb{H}}
\nc\bI{\mathbb{I}}
\nc{\bJ}{\mathbb{J}} 
\nc\bK{\mathbb{K}}
\nc\bL{\mathbb{L}}
\nc\bM{\mathbb{M}}
\nc\bN{\mathbb{N}}
\nc\bO{\mathbb{O}}
\nc\bP{\mathbb{P}}
\nc\bQ{\mathbb{Q}}
\nc\bR{\mathbb{R}}
\nc\bS{\mathbb{S}}
\nc\bT{\mathbb{T}}
\nc\bU{\mathbb{U}}
\nc\bV{\mathbb{V}}
\nc\bW{\mathbb{W}}
\nc\bY{\mathbb{Y}}
\nc\bX{\mathbb{X}}
\nc\bZ{\mathbb{Z}}
\nc\cA{\mathcal{A}}
\nc\cB{\mathcal{B}}
\nc\cC{\mathcal{C}}
\rnc\cD{\mathcal{D}}
\nc\cE{\mathcal{E}}
\nc\cF{\mathcal{F}}
\nc\cG{\mathcal{G}}
\rnc\cH{\mathcal{H}}
\nc\cI{\mathcal{I}}
\nc{\cJ}{\mathcal{J}} 
\nc\cK{\mathcal{K}}
\rnc\cL{\mathcal{L}}
\nc\cM{\mathcal{M}}
\nc\cN{\mathcal{N}}
\nc\cO{\mathcal{O}}
\nc\cP{\mathcal{P}}
\nc\cQ{\mathcal{Q}}
\rnc\cR{\mathcal{R}}
\nc\cS{\mathcal{S}}
\nc\cT{\mathcal{T}}
\nc\cU{\mathcal{U}}
\nc\cV{\mathcal{V}}
\nc\cW{\mathcal{W}}
\nc\cY{\mathcal{Y}}
\nc\cX{\mathcal{X}}
\nc\cZ{\mathcal{Z}}
\nc\bfA{\mathbf{A}}
\nc\bfB{\mathbf{B}}
\nc\bfC{\mathbf{C}}
\nc\bfD{\mathbf{D}}
\nc\bfE{\mathbf{E}}
\nc\bfF{\mathbf{F}}
\nc\bfG{\mathbf{G}}
\nc\bfH{\mathbf{H}}
\nc\bfI{\mathbf{I}}
\nc{\bfJ}{\mathbf{J}} 
\nc\bfK{\mathbf{K}}
\nc\bfL{\mathbf{L}}
\nc\bfM{\mathbf{M}}
\nc\bfN{\mathbf{N}}
\nc\bfO{\mathbf{O}}
\nc\bfP{\mathbf{P}}
\nc\bfQ{\mathbf{Q}}
\nc\bfR{\mathbf{R}}
\nc\bfS{\mathbf{S}}
\nc\bfT{\mathbf{T}}
\nc\bfU{\mathbf{U}}
\nc\bfV{\mathbf{V}}
\nc\bfW{\mathbf{W}}
\nc\bfY{\mathbf{Y}}
\nc\bfX{\mathbf{X}}
\nc\bfZ{\mathbf{Z}}
\nc\Gal{\mathrm{Gal}}

\nc{\dmo}{\DeclareMathOperator}
\nc{\wt}{\widetilde}
\rnc{\Re}{\operatorname{Re}}
\rnc{\Im}{\operatorname{Im}}
\rnc{\span}{\operatorname{span}}
\dmo{\rank}{rank}
\dmo{\End}{End}
\dmo{\Hom}{Hom}
\dmo{\Jac}{Jac}
\dmo{\Id}{Id}
\dmo{\Ann}{Ann}
\dmo{\Area}{Area}
\dmo{\CP}{\bC P^1}
\dmo{\rk}{rk}
\dmo{\rel}{rel}
\dmo{\ra}{\rightarrow}
\dmo{\TwistC}{\mathrm{Twist}(\bfC, \cM)}
\dmo{\Twist}{\mathrm{Twist}}
\dmo{\Star}{Star}
\dmo{\Sch}{Sch}

\rnc{\Col}{\operatorname{Col}}
\nc{\Cold}{\operatorname{Col}^{doub}}
\nc{\ColdB}{\operatorname{Col}^{doub}_{\bfB}}

\nc{\what}{\widehat}
\nc{\whatc}[1]{\widehat{#1}^c}

\nc{\ColOne}{\Col_{\bfC_1}}
\nc{\ColOneX}{\ColOne(X,\omega)}
\nc{\ColdX}{\operatorname{Col}^{doub}\left( X, \omega \right)}

\nc{\ColTwo}{\Col_{\bfC_2}}
\nc{\ColTwoX}{\ColTwo(X,\omega)}

\nc{\ColOneTwo}{\Col_{\bfC_1, \bfC_2}}
\nc{\ColOneTwoX}{\ColOneTwo(X,\omega)}

\nc{\MOne}{\cM_{\bfC_1}}
\nc{\MTwo}{\cM_{\bfC_2}}
\nc{\MOneTwo}{\cM_{\bfC_1, \bfC_2}}

\dmo{\For}{\cF}

\nc{\GL}{\mathrm{GL}^+(2, \bR)}

\nc{\codim}{\mathrm{codim}}

\newcommand{\A}{A}

\title[Contractive AIS and totally geodesic subvarieties]{Contractive orbit closures and the classification of totally geodesic subvarieties of Teichm\"uller space}
\author{Paul Apisa and Longsong Jia}
\date{}

\begin{document}

\begin{abstract}
We construct four new primitive rank two orbit closures, classify all totally geodesic subvarieties of Teichm\"uller space, and classify all invariant subvarieties in principal strata of abelian and quadratic differentials of rank at least two. 
\end{abstract}

\maketitle

    \vspace{-6mm}

\tableofcontents

\section{Introduction}

A stratum $\cH$ of abelian differentials is equipped with an action of $\mathrm{GL}(2, \bR)$. A closed invariant subset $\cM$ of $\cH$ is algebraic by Filip \cite{Fi2} and hence is called an \emph{invariant subvariety}. One of the most important questions in Teichm\"uller dynamics is to classify nontrivial invariant subvarieties, i.e. invariant subvarieties that are not full loci of covers, perhaps of degree one, of strata of abelian or quadratic differentials. By work of Eskin, Mirzakhani, and Mohammadi \cite{EM, EMM}, classifying these subvarieties is equivalent to classifying the $\mathrm{GL}(2, \bR)$ orbit closures in strata and the $\mathrm{SL}(2, \bR)$-invariant probability measures.

Our first main result is the discovery of new invariant subvarieties. We refer the reader to \cite{Wcyl} for a definition of rank and rel, which are also recalled below.

\begin{thm}\label{T:New}
There is a primitive arithmetic rank two rel zero invariant subvariety in $\cQ(1^{12}, -1^4)$ and primitive arithmetic rank two invariant subvarieties of codimension one in $\cQ(2^4), \cQ(4,2,2)$ and $\cQ(6,2)$.
\end{thm}

\begin{rem}
By Eskin-Filip-Wright \cite{EFW}, there are infinitely many primitive Teichm\"uller curves in the invariant subvariety in $\cQ(1^{12}, -1^4)$ and infinitely many primitive rank one orbit closures in the other three. 
\end{rem}

\begin{rem}
A surface in the primitive codimension one loci in $\cQ(2^4), \cQ(4,2,2)$ and $\cQ(6,2)$ produced in Theorem \ref{T:New} can be formed by gluing in a simple cylinder to a pole-pole saddle connection on a surface in the codimension one loci in $\cQ(2^3, -1^2)$, $\cQ(4,2,-1^2)$, and $\cQ(6, -1^2)$ discovered by Eskin-McMullen-Mukamel-Wright \cite{EMMW}.

More interestingly, the locus in $\cQ(1^{12}, -1^4)$ contains a Teichm\"uller curve generated by the unfolding of the hexagon in Figure~\ref{fig:flat_hexagon}. Its edge vectors lie in $\bZ[\sqrt{3},i]$ (see Figure~\ref{fig:hexagon_dimensions}). The $6$-differential on the double of the hexagon is a weight $12$ modular form on the modular curve $X_0(12)$. The equations cutting out the locus are given in Figure \ref{fig:partial_unfolding}.
\end{rem}

\begin{rem}
In \cite{Lam26}, Lam independently constructed the locus in $\cQ(1^{12}, -1^4)$ using Desboves quartics. Our construction is different and follows the Hurwitz-Hecke approach of Apisa\cite{Apisa2023}. 
\end{rem}

In the sequel, an abelian differential will be written as $(X, \omega)$ where $X$ is a Riemann surface and $\omega$ is a holomorphic $1$-form and whose zero set will be called $\Sigma$. Given $(X, \omega)$, there are two natural norms on $H^{1,0}(X)$. One is the \emph{Hodge norm}, whose square is $\mathrm{area}(\eta) := \frac{i}{2} \int_X \eta \wedge \overline{\eta}$. The other is the \emph{flat norm} $N_\omega(\eta) := \int_X |\eta \omega|$. 

Since $T_{(X, \omega)} \cH \cong H^1(X, \Sigma; \bC)$, it follows that if $(X, \omega) \in \cM$, then $T_{(X, \omega)} \cM \subseteq H^1(X, \Sigma; \bC)$. Let $p: H^1(X, \Sigma; \bC) \ra H^1(X; \bC)$ be the projection from relative to absolute cohomology. The \emph{rank} is half the dimension of $\mathrm{im}(p|_{T_{(X, \omega)} \cM})$ and \emph{rel} is the dimension of $\ker(p|_{T_{(X, \omega)} \cM})$. Rank is an integer since $\mathrm{im}(p|_{T_{(X, \omega)} \cM})$ is symplectic by Avila-Eskin-M\"oller \cite{AEM}. By Filip \cite{Fi2}, $p(T\cM)$ admits a Hodge structure, i.e. it decomposes into a sum of its $(1,0)$ and $(0,1)$ parts. Let $P: H^{1,0}(X) \ra p(T\cM)^{1,0}$ be the orthogonal projection in the Hodge norm. Say that $\cM$ is \emph{contractive} if $P$ is a contraction in the flat norm. 

One can verify that if $\cM$ is rank one or a full locus of branched covers of a stratum, then $\cM$ is contractive. We will see that Hurwitz-Hecke constructions, whose definition is recalled below, are also contractive (see Definition \ref{D:HH} and Proposition \ref{P:ContractivitySaturation}). This accounts for all currently known invariant subvarieties.

We will see below (see Theorem \ref{T:HurwitzHecke}) that showing that all invariant subvarieties are contractive would imply that those of rank at least three are trivial and that those of rank two are Hurwitz-Hecke. 

Recall that $\bP(\cM)$ refers to the elements of $\cM$ up to rescaling the abelian differential. If $\cM$ consists of genus $g$ surfaces, then its \emph{fiber dimension of $\cM$} is the dimension of the fiber of the forgetful map $\bP(\cM) \ra \cM_g$ over a generic point in the image. If $\cM$ is a locus of holonomy covers of an invariant subvariety $\cN$ in a stratum of genus $h$ quadratic differentials with $n$ poles, then the \emph{quadratic fiber dimension of $\cM$} is the fiber dimension of the forgetful map $\bP(\cN) \ra \cM_{h,n}$.  

\begin{thm}\label{T:HHLikePositiveFiberDimension}
The only nontrivial contractive orbit closures with positive fiber or quadratic fiber dimension are four examples discovered by Eskin-McMullen-Mukamel-Wright \cite{EMMW} in $\mathcal{Q}(1^3,-1^3), \mathcal{Q}(1^4,-1^4)$, $\mathcal{Q}(1^5,-1),$ and $\cQ(2^3, -1^2)$, and the two examples in $\cQ(1^{12}, -1^4)$ and $\cQ(2^4)$ from Theorem \ref{T:New}. 
\end{thm}

In the sequel, a \emph{totally geodesic submanifold} of Teichm\"uller space is a complex submanifold that is totally geodesic with respect to the Teichm\"uller metric. Since covering maps often furnish isometric embeddings of lower-dimensional Teichm\"uller spaces to higher-dimensional ones, we will call a totally geodesic submanifold \emph{primitive} if it is not in the image of such an embedding. 

\begin{cor}\label{C:TotallyGeodesicClassification}
The only primitive totally geodesic subvarieties of Teichm\"uller space are Teichm\"uller disks and four examples found in $\mathcal{T}_{1,3}, \mathcal{T}_{1,4}, \mathcal{T}_{2,1}$, and $\mathcal{T}_{3,4}$. 
\end{cor}
\begin{proof}[Proof of Corollary \ref{C:TotallyGeodesicClassification} given Theorem \ref{T:HHLikePositiveFiberDimension}:]
By Wright \cite{Wright2020}, the cotangent space of a $d$-dimensional totally geodesic subvariety determines a rank $d$ rel zero invariant subvariety whose quadratic fiber dimension is $d$ when $d > 1$. These are contractive by Jia \cite[Proposition 2.1]{Jia2026} and hence classified by Theorem \ref{T:HHLikePositiveFiberDimension}. The only rel zero examples on the list are the orbit closures in the principal stratum of quadratic differentials, which are totally geodesic by Kahn-Wright \cite{KahnWright2022}. 
\end{proof}
\begin{rem}
    Liu and Pu~\cite{LiuPu26} independently obtained the same classification of Theorem~\ref{C:TotallyGeodesicClassification} by different methods.
\end{rem}

The preceding classification also has consequences for the Weil-Petersson metric. See Wolpert~\cite{Wolpert} for the geometry of the Weil-Petersson completion and Burns, Masur and Wilkinson~\cite{BMW} for the dynamics of the Weil-Petersson geodesic flow.

\begin{cor}\label{C:WP-TotallyGeodesicClassification}
The primitive totally geodesic algebraic submanifolds of $\cM_{g,n}$ with respect to the Weil-Petersson metric are Teichm\"uller curves and the four surfaces described in Theorem \ref{C:TotallyGeodesicClassification}.
\end{cor}
\begin{proof}
This is immediate from Theorem~\ref{C:TotallyGeodesicClassification} and \cite[Theorem B and Corollary C]{HLZZ}
\end{proof}

\begin{rem}[Classifying Orbit Closures in Principal Strata]
By Kahn-Wright \cite{KahnWright2022}, orbit closures of rank at least two in principal strata of quadratic differentials corresponds to totally geodesic subvarieties. So the only such nontrivial orbit closure are the four in Corollary \ref{C:TotallyGeodesicClassification}.
\end{rem}

We extend this to principal strata of abelian differentials.

\begin{thm}\label{T:Principal} 
The only nontrivial rank at least two invariant subvarieties in principal strata of abelian differentials are the two identified in Theorem \ref{T:HHLikePositiveFiberDimension}, i.e. two holonomy covers of codimension one loci in $\cQ(2^3, -1^2)$ and $\cQ(2^4)$.

In general, rank $r$ invariant subvarieties in principal strata of abelian differentials are contractive with fiber dimension $r-1$.
\end{thm}

In work of Calsamiglia-Francaviglia-Deroin \cite{CDF23}, with later generalizations discovered by Winsor \cite{Winsor24, Winsor26}, it was shown that full rel invariant subvarieties in the principal stratum are trivial. In the opposite direction, Yang \cite{Yang26} showed that rel plus $1$ is an upper bound for rank for invariant subvarieties in the principal stratum. 

We mention that Benirschke \cite{Benirschke24LinearSystems} and Benirschke-Serv\'an \cite{BenirschkeServan24} imposed constraints on totally geodesic subvarieties and studied isometric embeddings of one Teichm\"uller space in another. Arana-Herrera and Wright \cite{AranaHerreraWright2024} showed that totally geodesic submanifolds in Teichm\"uller space are hierarchically hyperbolic. Benirschke-Dozier-Rached \cite{BDR24} thoroughly investigated the boundary of these submanifolds. 

We recall the Hurwitz-Hecke construction of Apisa \cite{Apisa2023}.

\begin{defn}[Hurwitz-Hecke Constructions]\label{D:HH}
Fix a finite group $G$ with a subgroup $H$ and an absolutely irreducible real $G$-representation $V$ with a one-dimensional space of $H$-invariants, i.e. $\dim V^H = 1$. Let $(\sigma_1, \hdots, \sigma_n)$ be a generating set of $G$ whose product is the identity. Let $\cL$ be the Hurwitz space of covers of $\bP^1$ with this monodromy. Given a surface $f: X \ra \bP^1$, let $g: Z \ra \bP^1$ be its Galois closure. Suppose that $V$ has multiplicity $r$ in $H^{1,0}(Z)$ and let $H^{1,0}(Z)[V]$ be the isotypic component. So $H^{1,0}(Z)[V]^H \subseteq H^{1,0}(X)$. Let $\cL'$ consist of $(X, \omega)$ where $X \in \cL$ and $\omega \in H^{1,0}(Z)[V]^H$. Let $\wt{\cM}$ be the sublocus of $\cL'$ in a fixed stratum $\cH$ where all the order of vanishing of $\omega$ has been moved to a subset $S$ of the fibers over the $n$ marked points on $\bP^1$. The points in $\wt{\cM}$ belong to a Hurwitz space and come equipped with a map to $\cH$ that forgets the morphism to $\bP^1$. Let $\cM \subseteq \cH$ be the image. Let $K$ be the smallest field over which $V$ is defined. For a Riemann surface $X$, let $\mathrm{Pic}^0_K(X)$ be $K$-linear combinations of points on $X$ modulo principal divisors and whose coefficients sum to $0$. Let $e_V: H^{1,0}(Z) \ra H^{1,0}(Z)[V]$ be the central projector and let $q: Z \ra X$ be the quotient map. Define
\[ \rho := \dim_K \left( \mathrm{im} \left( e_Vq^*\wt{H}_0(S; K) \ra \mathrm{Pic}^0_K(Z) \right) \right). \]
Then $\cM$ is called a \emph{Hurwitz-Hecke construction} if $2r + \rho = \dim \cM$. If this occurs then\footnote{By assumption, the dimension of $k := \ker(\wt{H}_0(S; K) \ra \mathrm{Pic}^0_K(X))$ is $|S|-\rho$. The elements of $\cM$ are in a subspace of $H^1(X, S; K)$ of dimension $2r+\rho$, since their image in $H^1(X)$ belongs to the $(2r)$-dimensional subspace $H^1(Z)[V]^H$ and where $|S|-\rho$ rel relations have been imposed by $k$. The claim now follows by work of McMullen-Mukamel-Wright \cite{MMW} described in Prop. 2.5 and Thm. 2.6 of \cite{Apisa2023}.} $\cM$ is a rank $r$ rel $\rho$ invariant subvariety with field of definition $K$. 
\end{defn}

\begin{thm}\label{T:HurwitzHecke}
Contractive invariant subvarieties of rank at least three are trivial.

If an invariant subvariety has rank at least two, then it is contractive if and only if it is Hurwitz-Hecke.

So there are no nontrivial Hurwitz-Hecke constructions of rank greater than two.
\end{thm}

\noindent \textbf{AI Disclosure} This project was conducted in conjunction with ChatGPT, with which the authors had profitable conversations. While the core mathematical ideas were human generated, almost all computations were handled by ChatGPT and then checked by the human authors. This includes the analysis of Coxeter groups and their actions on quotients by maximal parabolic subgroups, esp. the action of $F_4$ on the $24$-cell in $\bR^4$. All figures and tables were also made with ChatGPT.

\vspace{1mm}

\noindent \textbf{Acknowledgements} P.A. was partially supported by a Sloan Research Fellowship. L.J. is very grateful to his advisor, Gang Tian, for his constant encouragement and support. Both authors are very grateful to Alex Wright for numerous detailed conversations and for generously sharing his ideas. 

\section{Preliminaries on invariant subvarieties}

Suppose that $\cM$ is an invariant subvariety of rank $r \geq 2$. Let $(X, \omega) \in \cM$ and set $E := p(T_{(X, \omega)} \cM)^{1,0}$. (Note that $p(T\cM)$ has a Hodge structure by Filip \cite{Fi2}.) After removal of its base divisor $D$, $E$ defines a holomorphic map $X \ra \bP^{r-1}$ whose normalized image we call $Y$. The induced map $f: X \ra Y$ is a branched cover of degree $d$ with monodromy group $G$ on $G/H$ where the permutation action defines the cover and where $H \leq G$. Let $\sigma = (\sigma_i)_i$ be the inertia generators. 

In the sequel, $Z \ra Y$ will be the Galois closure of $f: X \ra Y$. Recall that a real irreducible representation of a group is called \emph{absolutely irreducible} if its complexification is also irreducible. This is equivalent to all $G$-equivariant endomorphisms being scalar. Given a $G$-representation $W$, let $W^H$ be the subspace of $H$-invariants. Given an irreducible representation $V$, let $W[V]$ be the $V$-isotypic component of $W$. The main result of this section is the following.

\begin{thm}\label{T:FirstCharacterizationOfContractive}
There is an absolutely irreducible real $G$-representation $V$ so that $p(T_{(X, \omega)} \cM)^{1,0} \subseteq H^{1,0}(Z)[V]^H$. Equality holds if and only if $\cM$ is contractive. The representation is faithful if $\cM$ is primitive.
\end{thm}

Consider the fiber product $X \times_Y X$ given by pairs $(x,y)$ so that $f(x) = f(y)$. The irreducible components of the fiber product are indexed by $G$-orbits on $G/H \times G/H$. Each component determines a correspondence and the \emph{Hecke algebra} of these correspondences is
\[ \bT := \mathrm{End}_G(\bR[G/H]) \cong \bR[H \backslash G/H].  \]

\begin{lem}\label{L:HeckeScalar}
The Hecke algebra acts by scalars on $p(T_{(X, \omega)} \cM)$.    
\end{lem}
\begin{proof}
The Hecke algebra acts by flat endomorphisms\footnote{By the argument of \cite[Lemma 3.2]{Jia2026}, after passing to
a dense open subset of $\mathcal M$, the maps $f:X\to Y$
form a locally topologically trivial family of branched covers. After passing to a further finite cover, we may suppose that monodromy preserves each irreducible component of $X\times_Y X$. This gives the desired flatness of the endomorphisms.} of the flat bundle $H^1_\cM$ whose fiber over $(X, \omega)$ is $H^1(X; \bC)$. It preserves $p(T\cM)$ since $p(T\cM)$ corresponds to an irreducible monodromy subrepresentation that has multiplicity $1$ in $H^1_\cM$ by Wright \cite[Theorem 1.5]{Wfield} and Eskin-Filip-Wright \cite[Proposition 4.8(i)]{EFW}. The claim now follows from Schur's lemma.
\end{proof}

\begin{cor}\label{C:PropertiesOfV}
There is an absolutely irreducible subrepresentation $V$ of $\bR[G/H]$ that appears with multiplicity $1$, i.e. $\dim V^H = 1$, and for which $E \subseteq H^1(Z; \bC)[V]^H$.
\end{cor}
\begin{proof}
By Lemma \ref{L:HeckeScalar}, there is an algebra homomorphism $\chi: \bT \ra \bR$ that records how an element acts on $p(T\cM)$. By Wedderburn's theorem, if $\bR[G/H] = \bigoplus V_i^{n_i}$ is the decomposition into pairwise nonisomorphic irreducible representations with multiplicity, then $\bT = \mathrm{End}_G(\bR[G/H])$ is a semisimple algebra whose simple factors are $\mathrm{Mat}_{n_i \times n_i}(F_i)$ where $F_i$ is the division algebra given by $G$-endomorphisms of $V_i$. Any morphism from a finite-dimensional semisimple algebra factors as a projection to a direct sum of simple factors followed by an embedding. It follows that there is some irreducible $V := V_i$ for which $n_i = 1$ and where $\mathrm{End}_G(V) = \bR$, which is equivalent to absolute irreducibility, so that $\chi(HgH)$ records the scalar by which $HgH$ acts on $(\bR[G/H])[V]^H$. By Lemma \ref{L:HeckeScalar}, $E \subseteq H^1(Z; \bC)[V]^H$.
\end{proof}

Let $V$ be the representation produced in Corollary \ref{C:PropertiesOfV}, using the same notation for its complexification. Identifying $H^{1,0}(X)$ with $H^{1,0}(Z)^H$, define $F := H^{1,0}(X) \cap H^1(Z; \bC)[V]$.

\begin{cor}\label{C:ValuesOffIsV}
Choose a non-branch point $z_0 \in Y$ and let $z$ be a local coordinate on an evenly covered disk $\bD$ about $z_0$. Let $\bD_1,\hdots,\bD_d$ be its lifts to $X$. Fix $\eta \in F$ and let $\eta_i = f_i(z)dz$ be its restriction to $\mathbb{D}_i$. Then $(f_1(z_0), \hdots, f_d(z_0)) \in V \subseteq \bC[G/H]$. Call this vector $v_\eta(z_0)$. For $\eta\ne0$ and any open neighborhood $U\subseteq\bD$ of $z_0$, the image of $v_\eta: U \ra V$ contains a basis of $V$.
\end{cor}
\begin{proof}
Lifting $\bD$ to $Z$ gives $G \times \bD$ where $G$ acts as usual on the first coordinate and trivially on the second. The restriction of $\eta$ to these disks belongs to $\bC[G] \otimes_{\bC} \mathrm{Hol}(\bD)$ where $\mathrm{Hol}(\bD)$ is the space of holomorphic maps from $\bD$ to $\bC$. Since $\eta$ is in $H^1(Z)[V]^H$, the restriction belongs to $(\bC[G/H])[V] \otimes \mathrm{Hol}(\bD)$, which establishes the first claim.

To see the second claim, we note that using a meromorphic differential on $Y$ regular and nonzero at $z_0$ in place of $dz$ gives us a holomorphic map $v_\eta$ from the universal cover $W$ of $Y$ punctured at the branch points and the zeros and poles of this differential to $V \subseteq \bC[G/H]$. Write the image of $z \in W$ as $f_z: G/H \ra \bC$. If $\gamma$ is a based loop in $Y$ (punctured as above), then this determines a group element $g$ in the monodromy representation and $f_{\gamma \cdot z} = f_z \circ g$. So $\mathrm{im}(v_\eta)$ is $G$-invariant and hence its span is $V$ since $V$ is irreducible. If $v_\eta(U)$ were contained in a proper subspace of $V$, then this would impose an algebraic condition on $v_\eta(U)$ that would hold on all of $\mathrm{im}(v_\eta)$ by analyticity. But the image spans $V$, which is a contradiction.
\end{proof}

\begin{cor}\label{C:Perpendicularity}
For $\beta \in H^{1,0}(X)$, the following are equivalent:
\begin{enumerate}
    \item For some nonzero $\alpha \in F$, $f_*(\alpha \wedge \overline{\beta}) = 0$.
    \item For all $\alpha \in F$, $f_*(\alpha \wedge \overline{\beta}) = 0$.
    \item $\beta \perp F$.
    \item If $V'$ is the sum of all pairwise nonisomorphic irreducible $G$-representations not isomorphic to $V$, then $\beta \in H^1(Z)[V']^H$.
\end{enumerate}
\end{cor}
\begin{proof}
We first show that (4) implies (2). Suppose that $\beta \in H^1(Z)[V']^H$. By Corollary \ref{C:ValuesOffIsV} with $\alpha_i,\beta_i$ denoting local coefficients, $\sum_{i=1}^d \alpha_i(z)\overline{\beta_i}(z) = 0$ by orthogonality of distinct isotypic components in $\bC[G/H]$. Therefore, $f_*(\alpha \wedge \overline{\beta}) = 0$.

Clearly (2) implies (1) and (3). For $(3)\Rightarrow(4)$, we saw above that $H^{1,0}(Z)[V']^H \subseteq F^{\perp}$, but these two spaces have the same dimension, so they coincide. 

It remains to show that (1) implies (4). In the notation of Corollary \ref{C:ValuesOffIsV}, the density of the measure $f_*(\alpha \wedge \overline{\beta})$ in a local coordinate $z$ is $\left( \sum_{i=1}^d \alpha_i(z)\overline{\beta_i}(z) \right) dz\wedge d\overline{z}$. Writing $\langle \cdot, \cdot \rangle$ for the standard Hermitian inner product on $\bC^d$ and $a = (\alpha_i)$ and $b = (\beta_i)$, we have that $\langle a(z), b(z) \rangle = 0$. Since the Hermitian product conjugates $b$, which is holomorphic, if we $\partial$-differentiate the inner product, we get $\langle a^{(k)}(z), b(z) \rangle = 0$ for any $k$. So for any fixed $w$, the function $\langle a(z), b(w) \rangle$ has all of its derivatives vanish at $z = w$ and hence $\langle a(z), b(w) \rangle = 0$ for all $z, w$. By Corollary \ref{C:ValuesOffIsV}, the values of $a$ on a small neighborhood contain a basis of $V$, so the image of $b$ is perpendicular to $(\bC[G/H])[V]$ and hence contained in $(\bC[G/H])[V']$. 

\end{proof}

Recall the following analogue of a result of Douglas \cite{Dou65} that was shown in \cite[Lemma 2.6]{Jia2026} (see also \cite[Theorem 1.6]{FGL25}).

\begin{lem}\label{L:FiniteAveraging}
Let $\mu$ be a complete finite measure, let $\mathcal A\subseteq L^1(\mu)$
be a finite-dimensional complex subspace, and let
$\Pi:\mathcal A\to\mathcal A$ be a complex-linear contractive
projection with $\Pi1=1$.
If $1,g_1,\ldots,g_s$ is a basis of its range and
$\Gamma=(g_1,\ldots,g_s)$, then, for $u \in \mathcal{A}$,
\[
\Gamma_*\bigl((u-\Pi u)\mu\bigr)=0.
\]
\end{lem}

\begin{prop}\label{P:ContractivitySaturation} $E = F$ if and only if $\cM$ is contractive.
\end{prop}

\begin{proof}
Fix $(X, \omega) \in \cM$. Let $d\mu=\frac{i}{2}\omega\wedge\overline{\omega} = |\omega^2|$. So $N_\omega(\beta)$ is just the $L^1(\mu)$-norm of $\frac{\beta}{\omega}$. Let $\mathcal{A}$ be the $g$-dimensional subspace of $L^1(\mu)$ given by functions of the form $\beta/\omega$ where $\beta \in H^{1,0}(X)$. 

Suppose first that $E = F$. For $\eta\in H^{1,0}(X)$, put $\beta=\eta-P\eta$. Then $\beta\in F^\perp$ and so $f_*(\omega\wedge\overline{\beta})=0$ by Corollary \ref{C:Perpendicularity}. Equivalently, the pushforward of the complex measure $\frac{\beta}{\omega} d\mu$ is $0$. This implies that
\[
\int_{f^{-1}(B)}\frac{\beta}{\omega}\,d\mu=0
\qquad\text{for every Borel set }B\subseteq Y.
\]
So $P\eta/\omega$ is constant on fibers of $f$ and satisfies $\int_{f^{-1}(B)} \frac{P\eta}{\omega} d\mu = \int_{f^{-1}(B)} \frac{\eta}{\omega} d\mu$ for any Borel subset $B$ of $Y$. This is the definition of $\bE[\frac{\eta}{\omega} | f]$, the conditional expectation with respect to the pullback of the Borel $\sigma$-algebra on $Y$. But conditioning is an $L^1$-contraction. 

For the reverse direction, consider the projection $\Pi: \mathcal{A} \ra \mathcal{A}$ given by sending $\beta/\omega$ to $P\beta/\omega$. By assumption, this is an $L^1$-contraction. Fix a basis $(\alpha_0 = \omega, \alpha_1, \hdots, \alpha_s)$ of $p(T\cM)^{1,0}$ and set $g_i = \alpha_i/\omega$. Note that the composite $X\xrightarrow{f}Y\to\bP^{r-1}$ determined by $p(T\cM)^{1,0}$ is, away from the zeros of $\omega$, given by $[1: g_1: \hdots : g_s]$. By Lemma \ref{L:FiniteAveraging} and generic injectivity of the normalization, $f_*( (\beta - P(\beta)) \wedge \overline{\omega}) = 0$. By complex conjugation and Corollary \ref{C:Perpendicularity}, for every $\beta$, $\beta - P\beta \in F^{\perp}$ where $P\beta$ is the projection to $E \subseteq F$. This implies that $E = F$.
\end{proof}

\begin{lem}\label{L:Primitive}
If $\cM$ is primitive, then $V$ is a faithful $G$-representation.
\end{lem}
\begin{proof}
Let $q: Z \ra X = Z/H$ be the quotient map. Let $N$ be the kernel of the $G$-action on $V$. Since $N$ fixes the pullback of $\omega$, primitivity implies that $N \leq H$ since otherwise $\omega$ is the pullback of a form under $X = Z/H \ra Z/\langle H, N \rangle$. Note that for $n \in N$, $ngH = g(g^{-1}ngH) = gH$ since $N$ is normal and contained in $H$. But the action of $G$ on $G/H$ is faithful, so $N$ is trivial.
\end{proof}

\begin{proof}[Proof of Theorem \ref{T:FirstCharacterizationOfContractive}:] The first statement is Corollary \ref{C:PropertiesOfV}, the second is Proposition \ref{P:ContractivitySaturation}, and the third is Lemma \ref{L:Primitive}.
\end{proof}

\section{Fiber dimension of invariant subvarieties}

Continuing with the notation of the previous section, let $\cM$ be an invariant subvariety that is not necessarily contractive. Let $\pi: \cM \ra \cM_g$ be the projection to moduli space. Let $(k+1)$ be the generic dimension of the fiber and recall that $k$ is called the \emph{fiber dimension}. Let $(X, \omega) \in \cM$ have zero divisor $\sum_i k_i z_i$ and set $J := \sum_i (k_i-1)z_i$ and $\Sigma = \bigcup_i \{z_i\}$. Identify $\wt{H}^0(\Sigma)$ with the collection of complex linear combinations $\sum_i c_i z_i$ for which $\sum_i c_i = 0$. The \emph{rel subspace} of $\cM$ is the subspace of these complex linear combinations that belong to $T_{(X, \omega)} \cM$. Recall that $d$ is the degree of the map $f: X \ra Y$ determined by $p(T_{(X, \omega)} \cM)^{1,0}$. 

A \emph{moveable point} on $Y$ is one that is not a branch point of $f$ or contained in the image of the base locus and so that the fiber over it contains a zero of $\omega$. We call such zeros \emph{moving zeros}. The main result of the section is the following. 

\begin{prop}\label{P:HighFiberImpliesTrivial}
If $\cM$ has fiber dimension at least two then $\dim(V) = 1$. If $\cM$ is primitive and has fiber dimension one, then all inertia elements are hyperplane reflections and, if $\dim(V) > 1$, then all zeros are moving.
\end{prop}

We begin by computing the fiber dimension. 

\begin{lem}\label{L:FiberDimension}
The kernel of $d\pi$ is $p(T\cM)^{1,0} \cap H^0(K_X(-J))$. 
\end{lem}
\begin{proof}
The fact that $p(T\cM)^{1,0} \cap H^0(K_X(-J))$ is contained in $\ker(d\pi)$ is immediate from Filip \cite[Theorem 4.2]{Fi1} and Kahn-Wright \cite[Corollary 2.3]{KahnWright2022}, so it remains to see the reverse inclusion. 

Let $(X, \omega_t)$ be a smooth path in the fiber with $\omega_0=\omega$. Then $\omega_t - \omega$ is holomorphic and so $\lim_{t \ra 0} \frac{\omega_t - \omega}{t} =: \omega'(0)$ is holomorphic too. Choose local coordinates $x_i$ on a neighborhood of each zero $z_i$ of $\omega$. In these coordinates we will suppose that $z_i = 0$. Let $z_i(t)$ be the location of the corresponding zero of $\omega_t$ at time $t$. So on this neighborhood, $\omega_t = (x_i - z_i(t))^{k_i}f_i(x_i,t)\,dx_i$ where $f_i$ is nonvanishing. So, letting primes denote derivatives in $t$,
\[ \omega'(0) = \left(-k_i z_i'(0)(x_i-z_i)^{k_i-1}f_i(x_i,0) + (x_i-z_i)^{k_i} f_i'(x_i,0)\right)dx_i, \]
which shows that $\omega'(0)$ vanishes to order at least $k_i-1$ at $z_i$.
\end{proof}

\begin{lem}\label{L:SameOrder}
The form $\omega$ vanishes to the same order at all preimages of a moveable point. 
\end{lem}
\begin{proof}
Fix a moveable point $p$ and choose a holomorphic $1$-form $\omega'\in E$ that does not vanish on its preimage. So $g := \frac{\omega}{\omega'}$ is a function $g: X \ra \bP^1$ that factors through $f$. Since $\omega = g \omega'$, $\omega$ vanishes to the same order at all points in $f^{-1}(p)$.
\end{proof}

\begin{lem}\label{L:DimFiber}
If $Y = \bP^1$ and $\cM$ is contractive, then $k$ is the number of moveable points.
\end{lem}
Under these hypotheses, we can visit all points in the fiber of $\pi$ by scaling $\omega$ and freely varying the moveable points. 
\begin{proof}
Let $\ell$ be the number of moveable points. In an affine chart containing all such points $u_i$, set $\omega_i := \frac{\omega}{f-u_i}$. Note that $f-u_i$ vanishes to order $1$ at each preimage of $u_i$. By Lemma \ref{L:SameOrder}, $\omega_i$ is holomorphic and necessarily in $p(T\cM)^{1,0}$ based on how $\bT$ acts on it and using the characterization of contractivity in Theorem \ref{T:FirstCharacterizationOfContractive}. By Lemma \ref{L:FiberDimension}, these forms belong to $\ker(d\pi)$. The linear independence of $(1, (f-u_1)^{-1}, \hdots, (f-u_\ell)^{-1})$ shows that the elements of $\{\omega\} \cup \{\omega_i\}_{i=1}^\ell$ are linearly independent tangent vectors.

Notice that if $X$ is fixed, then so is the correspondence that picks out $E = p(T\cM)^{1,0}$ and hence so is the map $f: X \ra \bP^1$. Therefore, the zeros in the base locus and at preimages of branch points are unmoveable. Since a form in $H^{1,0}(X)$ is determined up to scale by its zero divisor, the only freedom we have to move in the fiber of $\pi$ is to move the moveable points. So the fiber dimension is at most and hence exactly $\ell$.
\end{proof}

\begin{lem}\label{L:ResidueRestrictions}
For $\alpha, \gamma \in p(T\cM)^{1,0}$, $\beta$ a holomorphic $1$-form Hodge-orthogonal to this subspace, and an element $\sum_{z\in\Sigma} c_z z$ of the rel subspace, 
\[ \sum_{z \in \Sigma} \mathrm{Res}_z \left( \frac{\int_z^x \alpha}{\omega}\gamma \beta \right) = 0 \quad \text{and} \quad \sum_{z \in \Sigma} c_z  \mathrm{Res}_z \left( \frac{\gamma \beta}{\omega} \right) = 0.\]
\end{lem}
\begin{proof}
For the first identity, extend $\gamma$ and $\beta$ to local sections of the Hodge bundle over $\cM$ subject to the condition that they remain in the flat subbundles determined by $p(T\cM)$ and its symplectic complement. In particular, the Hodge pairing between $\gamma$ and $\beta$ over all points in $\cM$ is $0$. By the Ahlfors variational formula, $(d\pi(v))(\gamma\beta) = 0$ for all $v \in T_{(X, \omega)} \cM$. For $\alpha \in p(T_{(X, \omega)} \cM)^{1,0}$ we have $\alpha \in T_{(X, \omega)} \cM$ by Filip \cite[Theorem 4.2]{Fi1}. This yields the first formula by Kahn-Wright \cite[Corollary 2.3]{KahnWright2022}. 

For the second identity, choose a smooth function $h\colon X\to\mathbb C$ equal to $c_z$ on a small disk $D_z$ about each $z\in\Sigma$. Then $dh$ represents the given rel class. Writing $X'=X\setminus\bigcup_{z\in\Sigma}D_z$, we obtain from
\cite[Theorem 1.1]{KahnWright2022} and Stokes' theorem that
\[
  0=\langle d\pi(dh),\gamma \beta\rangle
   =\frac{1}{2i}\int_{X'} d\!\left(h\,\frac{\gamma \beta}{\omega}\right)
   =-\pi\sum_{z\in\Sigma} c_z
       \operatorname{Res}_z\!\left(\frac{\gamma \beta}{\omega}\right).
\]
\end{proof}

\begin{lem}\label{L:EndpointOrthogonality}
Suppose that there is a collection of points $p_1, \hdots, p_\ell$ on $Y$ that are neither branch points nor images of $D$ and whose preimages contain zeros of $\omega$, which we write as $(z_1, \hdots, z_s)$. Suppose that it is possible to fix all branch points and images of $D$ on the fixed curve $Y$ while moving the points $p_1(t), \hdots, p_\ell(t)$ with a free parameter $t$ within $\cM$. If $\alpha \in p(T\cM)^{1,0}$, then the rel class represented by $z_i\mapsto\alpha(z_i'(0))$ (zero at stationary zeros) is in $T_{(X, \omega)}\cM$. 

Moreover, if $\beta \perp p(T\cM)^{1,0}$, then the values $b_i := \beta(z_i'(0))$ satisfy $\sum_i k_i a_i b_i = 0$ for all $(a_i)$ in the rel subspace. 
\end{lem}
\begin{proof}
By Filip \cite[Theorem 4.2]{Fi1}, $\alpha \in T_{(X, \omega)} \cM$ and remains a tangent vector along our deformation. So its derivative is tangent to $\cM$ as well. Since $\alpha$ has constant absolute periods, the derivative is a rel vector. Given an arc $\gamma$ between $z_i(t)$ and $z_j(t)$, its period is $\int_{z_i(t)}^{z_j(t)} \alpha$ and the derivative of the period is $\alpha(z_j'(0)) - \alpha(z_i'(0))$. 

For the final claim, let $(X, \omega_t)$ be the path specified in the lemma statement. Set $\gamma=\left.\frac{d}{dt}\right|_{t=0}\omega_t \in p(T_{(X, \omega)} \cM)^{1,0}$. Choose a local coordinate
$u$ centered at $z_i$ and let $z_i(t)$ be the zero at time $t$; so,
\[
  \omega_t=(u-z_i(t))^{k_i}h_i(u,t)\,du,
  \qquad h_i(0,0)\ne 0.
\]
Differentiating at $t=0$ and dividing by $\omega$ gives
\[
  \frac{\gamma}{\omega}
  =-\frac{k_i z_i'(0)}{u}
   +\frac{\partial_t h_i(u,0)}{h_i(u,0)}.
\]
The second term is holomorphic at $z_i$. So writing $\beta=B_i(u)\,du$,
\[
  \operatorname{Res}_{z_i}\!\left(\frac{\gamma\beta}{\omega}\right)
  =-k_i z_i'(0)B_i(0)
  =-k_i\beta_{z_i}\bigl(z_i'(0)\bigr)
  =-k_i b_i.
\]
In particular, stationary zeros contribute zero. Applying the second
identity of Lemma \ref{L:ResidueRestrictions} to any rel vector $a=(a_z)_{z\in\Sigma}$ gives
\[
  0=\sum_{z\in\Sigma}a_z
       \operatorname{Res}_z\!\left(\frac{\gamma\beta}{\omega}\right)
   =-\sum_{i=1}^s k_i a_i b_i,
\]
as claimed.
\end{proof}

\begin{lem}\label{L:CoxeterAndHyperplane}
If $k > 0$ and $\cM$ is primitive, then all inertia elements are hyperplane reflections.
\end{lem}
\begin{proof}
Let $p \in Y$ be a moveable point, whose fiber consists of zeros by Lemma \ref{L:SameOrder}, and move it into a branch point with inertia $\sigma$. This passes to the codimension-one boundary of $\cM$. If $C$ is the set of vanishing cycles, then by Mirzakhani-Wright \cite[Theorem 2.9]{MirWri}, the annihilator of $C$ in $T_{(X, \omega)} \cM$ has codimension one. So the annihilator of $C$ in the rel subspace $R$ has codimension at most one. Identify the points in the fiber of $p$ with elements of $G/H$. Let $R_p \subseteq \bC[G/H]$ be the restriction of $R$ to the fiber of $p$. Since $C$ contains arcs joining $gH$ to $\sigma gH$, the image of its annihilator in $R_p$ is a subset of $R_p^\sigma$, i.e. the $\sigma$-fixed point set of $R_p$. This must have codimension $0$ or $1$ in $R_p$. By considering the rel classes formed in Lemma \ref{L:EndpointOrthogonality} and applying Corollary \ref{C:ValuesOffIsV}, we see that $R_p$ contains $V \subseteq \bC[G/H]$. So $\dim V^{\sigma} \geq \dim V-1$, which suffices by Lemma \ref{L:Primitive}.
\end{proof}

\begin{proof}[Proof of Proposition \ref{P:HighFiberImpliesTrivial}:]
Lemma \ref{L:CoxeterAndHyperplane} gives the statement about fiber dimension one. So suppose that there are two moveable points $p$ and $q$, which we collide. Fix $q$ and move $p$ into it. For each $i$ and $a\in R$, there is a vanishing cycle joining the $i$th point in $f^{-1}(p)$ to the point it collides with in $f^{-1}(q)$ that evaluates on $a$ to $a_{q,i}-a_{p,i}$. This shows that the image of $\mathrm{Ann}(C) \cap R$ under $\Delta(a):=(a_{q,i}-a_{p,i})_i$ is $0$, of codimension at most one in $\Delta(R)$, so $\dim V = 1$. The same argument gives the final claim.
\end{proof}

\section{Principal strata}

The proof of Theorem \ref{T:Principal} is the main objective of this section.

\begin{proof}[Proof of Theorem \ref{T:Principal} given Theorem \ref{T:HHLikePositiveFiberDimension}:]
The first claim of Theorem \ref{T:Principal} follows from the second and Theorem \ref{T:HHLikePositiveFiberDimension}, so suppose that $\cM$ is an orbit closure of rank $r > 1$ in a principal stratum of abelian differentials. The claim about fiber dimension is Lemma \ref{L:FiberDimension}.

Let $(X, \omega) \in \cM$ be a point and let $P: H^{1,0}(X) \ra p(T\cM)^{1,0}$ be the Hodge-orthogonal projection. Let $\alpha$ be a holomorphic $1$-form and define
\[
  \eta=P\alpha,\qquad \beta=\alpha-\eta,\qquad h=\eta/\omega,
  \qquad dA_\omega=\frac{i}{2}\,\omega\wedge\overline{\omega}.
\]
It will suffice to show that the complex measure $h_*((\beta/\omega)\,dA_\omega)$ vanishes. We explain the sufficiency now. Since $\alpha/\omega=h+\beta/\omega$, this vanishing implies
\[ \bE_{dA_\omega}\!\left[ \frac{\alpha}{\omega}\,\middle|\,h\right]=h. \]
Taking $L^1(dA_\omega)$ norms yields
\[
  \int_X |\omega (P\alpha)|
    =\int_X |h|\,dA_\omega
    \leq \int_X \left|\frac{\alpha}{\omega}\right|\,dA_\omega
    =\int_X |\omega\alpha|,
\]
which is the definition of contractivity. 

We now explain why $h_*((\beta/\omega)\,dA_\omega) = 0$. If $h$ is constant,
then the pushforward is a $\delta$-measure of mass $\frac{i}{2}\int_X \beta \wedge \overline{\omega}$ supported at the image of $h$. But this integral is zero by assumption. So suppose that $h$ is nonconstant. Consider the family of differentials $\eta - t\omega$, whose moving zeros $x_j(t)$, for regular $t$, occur at $h^{-1}(t)$ and hence satisfy $dh(\dot x_j(t))=1$. (By local openness of the fiber in $E$ and scaling, this family belongs to $\cM$ for all sufficiently large $|t|$.) By the first assertion of Lemma \ref{L:EndpointOrthogonality}, the class of $(\omega(\dot{x}_j(t)))_j$ belongs to the rel subspace. Since this subspace is defined over $\mathbb R$, so does its complex conjugate. Therefore, by the second assertion
of Lemma \ref{L:EndpointOrthogonality},
\[
  0=\sum_j \beta(\dot x_j(t))\,
                 \overline{\omega(\dot x_j(t))}
   =\sum_{h(x)=t}\frac{\beta}{dh}(x)\,
                 \overline{\frac{\omega}{dh}(x)}.
\]
Fixed zeros contribute zero. The last sum is the density of $h_*((\beta/\omega)\,dA_\omega)$ with respect to Euclidean area in the $t$-plane. It is real analytic on the connected set of finite regular values of $h$, and so vanishes there identically. The other fibers are finite and have zero area, proving the claim.
\end{proof}

\section{Contractive subvarieties have small fiber dimension}

Continue to use the notation of the previous sections. The main result of this section will be the following. Let $L$ be the restriction of $\cO(1)$ on $\bP^{r-1}$ to $Y$. 

\begin{prop}\label{P:HH}
If $\cM$ is a nontrivial primitive rank $r$ contractive subvariety, then $Y = \bP^1$, $L = \cO(r-1)$, and the fiber dimension is at most one. In particular, $\deg(D) = (2g_X - 2) - \frac{|G|}{|H|}(r-1)$
\end{prop}

We will end the section with a proof of the second half of Theorem \ref{T:HurwitzHecke} and a technical result (Proposition \ref{P:Technical}) to be used in Section \ref{S:PositiveQuadraticFiberDimension}. Suppose in the sequel that $\cM$ is contractive. Since $\cM$ is assumed to be nontrivial, $\dim(V) > 1$. Since it is primitive, $V$ is a faithful $G$-representation. For $(X, \omega) \in \cM$, let $D$ be the common zero divisor of forms in $p(T_{(X, \omega)} \cM)^{1,0}$. 

\begin{lem}\label{L:KeyEstimate}
$\deg(L) + \frac{1}{d} \deg D \leq \dim F - (g_Y-1)(\dim V - 2).$
\end{lem}
\begin{proof}
The elements of $E$ correspond to the pullbacks to $Y$ of sections of $\cO(1)$. On a neighborhood of a point in $X$, the $\cO_X$-module generated by their pullbacks to $X$ is $K_X(-D)$. Therefore, $f^*L = K_X(-D)$ and so
\[ d\deg(L) = (2g_X-2)-\deg(D). \]
By Riemann-Hurwitz,
\[ d\deg(L) + \deg(D) = d(2g_Y-2) + \sum_i I_i, \]
where the sum is over elements of $\sigma$ and $I_i = d - \mathrm{cyc}(\sigma_i)$, where $\mathrm{cyc}(\sigma_i)$ is the number of cycles of $\sigma_i$ acting on $G/H$. Let $c_i := \codim \mathrm{Fix}_{\sigma_i}(V)$. Note that $I_i \leq \frac{dc_i}{2}$. So,
\[ \sum_i I_i \leq \frac{d}{2} \sum_i c_i = \frac{d}{2} \left( 2\dim F - (\dim V)(2g_Y-2) \right), \]
where the equality follows from equivariant Riemann-Hurwitz (cf. Apisa \cite[Lemma 2.1]{Apisa2023} for $g_Y=0$), which gives
\[ 2\dim F = (2g_Y-2)\dim V + \sum_i c_i. \]
So, 
\[ \begin{aligned} \deg(L) + \frac{1}{d} \deg D &\leq (2g_Y-2) + \dim F - (\dim V)(g_Y-1) \\ &= \dim F - (\dim V - 2)(g_Y - 1). \end{aligned} \]
\end{proof}

\begin{lem}\label{L:CoversOfP1}
$Y = \bP^1$.
\end{lem}
\begin{proof}
Suppose that $g_Y > 0$. Write $L = \cO_Y(D_Y)$ where $D_Y$ is a nonzero effective divisor on $Y$. By Riemann-Roch and since we have at least $r$ independent sections of $L$,
\[ r \leq h^0(Y, L) = \deg(L) + (1-g_Y) + h^0(K_Y(-D_Y)) \leq \deg(L) \]
where the last inequality holds since $g_Y > 0$. Combining this estimate with Lemma \ref{L:KeyEstimate},
\[ r \leq r + \frac{\deg D}{d} \leq r - (g_Y-1)(\dim V -2). \]

Suppose in order to deduce a contradiction that equality holds throughout the previous equation, i.e. either $g_Y = 1$ or $\dim V = 2$. This implies that $D = 0$. Since the estimates in the previous lemma are also sharp, we have that $c_i = 1$ and $I_i = \frac{d}{2}$ for all inertia generators $\sigma_i$. In particular, all inertia generators act without fixed points. Therefore, if $q: Z \ra X = Z/H$ is the quotient map, then $q^* K_X$ is isomorphic to $K_Z$ since $q$ is unramified. Let $\pi=f\circ q$ and let $s_\omega\in H^0(Y,L)$ be the section corresponding to $\omega$. Since $D = 0$, the divisor of $q^* \omega$ is the same as the divisor of $\pi^* s_\omega$, which is $G$-invariant. So $G$ preserves the line $\bC q^*\omega$ and so $\dim V = 1$, a contradiction. 
\end{proof}

\begin{lem}\label{L:LineBundle}
$L = \cO(r-1)$ and the degree of the base locus is 
\[ \deg(D) = (2g-2) - \frac{|G|}{|H|}(r-1). \]
\end{lem}
\begin{proof}
Clearly $E \subseteq H^0(Y, L)$. To see that $H^0(Y, L) \subseteq F$, we let $s$ be a section of $L$ and let $s_\omega$ be the section corresponding to $\omega$. Pulling $s$ back to $X$ gives a holomorphic $1$-form $\eta \in H^0(K(-D))$. Moreover, $\eta = (g \circ f) \omega$ where $g:= s/s_\omega$. By definition of $F$ and since $\bT$ acts on $\eta$ via the same character that determines its action on $\omega$, we have that $\eta \in F$ as desired. So $L$ is a line bundle on $\bP^1$ with $h^0(L) = r$, giving that $L = \cO(r-1)$. The degree formula follows since $f^*L = K_X(-D)$.
\end{proof}

\begin{proof}[Proof of Proposition \ref{P:HH}:] This is Lemma \ref{L:CoversOfP1}, Proposition \ref{P:HighFiberImpliesTrivial}, and Lemma \ref{L:LineBundle}.
\end{proof}

\begin{proof}[Proof of Theorem \ref{T:HurwitzHecke}, part two:] Hurwitz-Hecke constructions are contractive by Proposition \ref{P:ContractivitySaturation}. We will now prove the reverse implication. Let $\cM$ be nontrivial and contractive. The group $G$, subgroup $H$, and absolutely irreducible real representation $V$ with $\dim V^H = 1$ defined in Section~2 have the desired properties by Corollary \ref{C:PropertiesOfV}. The locus $\cM$ consists of covers of $\bP^1$ by Lemma \ref{L:CoversOfP1}. The description of $p(T\cM)$ in terms of the action of the double coset algebra is given by Lemma \ref{L:HeckeScalar} and Proposition \ref{P:ContractivitySaturation}. With $r$ and $\rho_0$ the rank and rel, respectively, of $\cM$ and $f: X \ra \bP^1$ a cover in $\cM$ with holomorphic $1$-form $\omega$ and a Galois closure $g: Z \ra \bP^1$, these results give that $2r = \dim H^1(Z)[V]^H$. Let $q: Z \ra X$ be the quotient map. Let $\rho$ be as in Definition \ref{D:HH}. It remains to show that $\rho_0 = \rho$. 

Let $K$ be the smallest totally real number field over which $V$ is defined. Let $S$ be the zeros of $\omega$ and set $\wt{S} := g^{-1}(f(S))$. Let $R$ be the subspace of $\wt{H}^0(S; K)$ that belongs to $T_{(X, \omega)} \cM$. Let $A$ be its annihilator in $\wt{H}_0(S; K)$. Set $B := \ker\left( \wt{H}_0(S;K) \ra \mathrm{Pic}^0_K(Z) \right)$ where the map sends $\lambda$ to the divisor class of $e_V q^* \lambda$. 

Since we have already seen that $\dim_K R \leq \rho$, it suffices to show that 
$\dim_K A \leq |S|-1-\rho = \dim_K B.$ We will achieve this by showing that elements of $\wt{H}_0(S; K)$ that annihilate $R$ are sent to $0$ under the map to $\mathrm{Pic}^0_K(Z)$. Let $\lambda$ be an element of $\wt{H}_0(S; K)$ that annihilates $R$. Choose an element $\gamma_0$ of $H_1(X, S; K)$ whose boundary is $\lambda$. Then $\gamma_0$ defines a functional on $p(T\cM)$ given by pairing with an absolute cycle $\eta_0\in H_1(X;K)$. Then $\gamma := \gamma_0 - \eta_0$ also has boundary $\lambda$ and vanishes on $T\cM$. Let $\wt{\gamma}$ be its transfer $q^*\gamma$ to $Z$. Select a basis $(k_j)$ of $K$ as a $\bQ$-vector space and, rescaling the basis to clear denominators, write $e_V\wt{\gamma} = \sum_j k_j \gamma_j$ where $\gamma_j \in H_1(Z, \wt{S}; \bZ)$. It suffices to show that $\partial\gamma_j$ is trivial in $\mathrm{Pic}^0(Z)$. Write $e_V = \sum_{g \in G} a_g g$ where $a_g \in K$. For a field embedding $\sigma: K \ra \bR$, set $\sigma(e_V) := \sum_{g \in G} \sigma(a_g) g$. It suffices to show that $\sigma(e_V\wt{\gamma})$ pairs trivially with all elements of $H^{1,0}(Z)$ for every field embedding $\sigma: K \ra \bR$.

So let $\beta$ be a holomorphic $1$-form on $Z$ and let $\sigma$ be a field embedding of $K$ into $\bR$. The pushforward of $\beta$ to $X$ on a neighborhood $U$ that does not contain branch points of $q: Z \ra X$ is the sum of the pullbacks of $\beta$ by local inverse branches. So
\[ \begin{aligned} \int_{\sigma(e_V q^*\gamma)} \beta &= \sum_g \sigma(a_g) \int_{g_* q^*\sigma(\gamma)} \beta \\ &= \sum_{g \in G} \sigma(a_g) \int_{\sigma(\gamma)} q_* g^* \beta = \int_{\sigma(\gamma)} q_*(\sigma(e_V) \beta) = 0. \end{aligned} \]
The final equality holds since $q_* \sigma(e_V) \beta$ belongs to $p((T\cM)^\sigma)^{1,0}$. By Filip \cite[Theorem 4.2]{Fi1}, it also belongs to $(T\cM)^\sigma$ and hence is annihilated by $\sigma(\gamma)$. 
\end{proof}

We end by recording an argument that we will need in the sequel based on the ideas developed in this section.

\begin{prop}\label{P:Technical}
There is no subgroup $J$ so that $H \leq J < G$ with an irreducible $J$-representation $V'$ so that $\dim(V') > 1$, $\dim((V')^H) = 1$, and $\mathrm{Ind}_J^G(V') = V$.
\end{prop}
\begin{proof}
Suppose not. Consider the degree-$d'$ map $f': X \ra Y' := Z/J$. Let $L'$ be the pullback of $L$ by $u:Y'\to Y$. Let $W'$ be the $V'$-isotypic component of $H^1(Z';\bC)$, where $Z'$ is the Galois closure of $f'$. As in Lemma \ref{L:KeyEstimate},
\[ \deg(L') + \frac{1}{d'} \deg(D) \leq (2g_{Y'}-2)+ \frac{1}{2}\left( \dim (W')^H - \dim(V')(2g_{Y'}-2) \right). \]
One checks that $2r = \dim H^1(Z;\bC)[V]^H = \dim (W')^H$. As above, $g_{Y'} = 0$. 

Let $t$ be an affine coordinate on $Y = \bP^1$. There is a $G$-equivariant map $\Theta: V_\bC \ra H^{1,0}(Z)$, so that $\Theta, t\Theta, \hdots, t^{r-1} \Theta$ are holomorphic and form a basis of $\operatorname{Hom}_G(V_\bC,H^{1,0}(Z))$. Since $V=\operatorname{Ind}_J^G V'$, Frobenius
reciprocity gives the restrictions of these elements to $V' \subseteq V$ as a basis of $\operatorname{Hom}_J(V'_{\mathbb C},H^0(Z,K_Z))$.

Fix $s\in H^0(Y',L')$. View $s$ as a meromorphic function on $Y'$
with poles bounded by $(r-1)u^*(\infty)$. Since $t^{r-1}\Theta$ is
holomorphic, every differential in the image of $\Theta$ vanishes along the pullback of $(r-1)(\infty)$ to $Z$. Let $S$ be the pullback of $s$ to $Z$. Then $S\Theta|_{V'_\bC}$ is holomorphic and $J$-equivariant. So there is a polynomial $P$ of degree at most $r-1$ so that $P(t)\Theta|_{V'_\bC} = S\Theta|_{V'_\bC}$ and so $S = P(t)$. So $H^0(Y', L') = u^*H^0(Y, L)$. But since $g_{Y'} = g_Y = 0$ and since $\deg(L')$ is the product of $\deg(L)$ with the degree of $Y' \ra Y$, this violates Riemann-Roch. 
\end{proof}

\section{Contractive rank threes are trivial}\label{S:NoRankThree}

In this section, we prove the following results:

\begin{thm}\label{T:PositiveFibersFromHigherRank}
Every primitive contractive invariant subvariety of rank at least three has positive fiber dimension.
\end{thm}

\begin{cor}\label{C:PositiveFiber}
There are no primitive contractive invariant subvarieties of rank at least three. 
\end{cor}
\begin{proof}[Proof of Corollary \ref{C:PositiveFiber} given Theorem \ref{T:PositiveFibersFromHigherRank}:] Suppose not and let $\cM$ be the invariant subvariety with a point $(X, \omega) \in \cM$. By Proposition \ref{P:HighFiberImpliesTrivial}, $k=1$. Let $p$ be a moveable point on $Y = \bP^1$. Since the zeros are supported on the fibers of $p$, the rel subspace is contained in $\bC[G/H]/\bC \cdot (1, \hdots, 1)$ once we choose an equivariant identification of $f^{-1}(p)$ with $G/H$. We have seen in Lemma \ref{L:CoxeterAndHyperplane}, that moving the point $p$ into a branch point $b$ is a codimension one degeneration to $(X, \omega') \in \cM'$. Using that $V \subseteq \bC[G/H]$ is contained in the rel subspace of $\cM$ shows that every vanishing cycle of the degeneration pairs nontrivially with some rel vector and hence $\mathrm{rank}(\cM') = \mathrm{rank}(\cM)$ by \cite[Lemma 3.8]{ApisaWrightHighRank}. Since $p(T_{(X, \omega)} \cM) = p(T_{(X, \omega')} \cM')$, $\cM'$ is contractive. If $\cM'$ were not primitive, then $(X, \omega)$ would be a translation cover of a lower genus translation surface, contradicting the primitivity of $\cM$. So $\cM'$ is primitive and contractive, it has positive fiber dimension by Theorem \ref{T:PositiveFibersFromHigherRank}, which is a contradiction. 
\end{proof}

Let $\cM$ be as in Theorem~\ref{T:PositiveFibersFromHigherRank}, with rank $r$ and fiber dimension $k$, and let $(X,\omega)\in\cM$ be a generic point. By Proposition~\ref{P:HH} and Lemma~\ref{L:LineBundle}, $Y=\bP^1$ and $E$ is identified with $H^0(Y,L)$, where $L\simeq\cO_{\bP^1}(r-1)$. Let $D_P$ be the zero divisor of the section $s_\omega\in H^0(Y,L)$ corresponding to $\omega$. Choose an affine coordinate $y$ on $\bP^1$ such that $\infty$ is a regular value of $f$ outside $\mathrm{supp}(D_P)$, and fix $a\in\mathrm{supp}(D_P)$.

Suppose that the fiber dimension of $\cM$ is zero. For the projection $\pi:\cM\to\cM_{g}$, we then have $\ker d\pi_{(X,\omega)}=\bC[\omega]$. Set $\beta:=\frac{\omega}{f-a}$. Since $\beta$ corresponds to the section $\frac{s_\omega}{y-a}$ of $L$, we have $\beta\in E$. By Filip \cite[Theorem 4.2]{Fi1}, its relative cohomology class $[\beta]$ belongs to $T_{(X,\omega)}\cM$. Since $\frac{\beta}{\omega}$ is nonconstant, we have $[\beta]\notin\bC[\omega]$ and hence $d\pi([\beta])\ne0$.

As in the appendix of \cite{Jia2026}, we may choose the quotient maps and their Galois closures holomorphically. We identify the target curves with $\bP^1$ and the corresponding line bundles with $\cO_{\bP^1}(r-1)$. Since the multiplicities of the zeros of $s_\omega$ are locally constant on the generic locus, the chosen zero $a$ varies holomorphically after shrinking the neighborhood.

For all points $(X',\omega')\in \cM$ near a generic point $(X,\omega)$, we choose the root $a'$ on $f'(X')$ holomorphically. This gives us a holomorphic vector field whose value at $(X',\omega')$ is $[\beta']$, where  $\beta'=\frac{\omega'}{f'-a'}$. Let
\[\epsilon\longmapsto (X_\epsilon,\omega_\epsilon)\]
be its integral curve through $(X,\omega)$, parametrized by a disk $\Delta$ centered at $0$. Write $f_\epsilon:X_\epsilon\to\bP^1$ for the corresponding maps, $a_\epsilon$ for the chosen zero of $s_{\omega_\epsilon}$, and $\beta_\epsilon:= \frac{\omega_\epsilon}{f_\epsilon-a_\epsilon}$. Let $Z_\epsilon$ be the Galois closure of $f_\epsilon$, with quotient map $\kappa_\epsilon:Z_\epsilon\to X_\epsilon=Z_\epsilon/H$, and set $\rho_\epsilon=f_\epsilon\circ \kappa_\epsilon$. Write $\kappa=\kappa_0$ and $\rho=\rho_0$.

Now let $N:=\ker(G\rightarrow\mathrm{PGL}(V))$. By Lemma~\ref{L:Primitive}, $V$ is faithful. Since $V$ is real and $G$ is finite, either $N=1$ or $N=\{1,\tau\}$, where $\tau$ acts on $V$ as $-I$. Consider the factorization
\[X_\epsilon\xrightarrow{\varpi_\epsilon} C_\epsilon:=Z_\epsilon/(HN)\xrightarrow{\bar f_\epsilon}\bP^1 \]
 Write $C=C_0$ and $\varpi=\varpi_0$.

\begin{prop}\label{P:r3-cover}
  Suppose that $k=0$. Then $N=\{1,\tau\}$, $\varpi$ is a holonomy double cover, and at most one branch value of $\rho$ has inertia group $N$.
\end{prop}
We deduce the proposition from the following lemma.

\begin{lem}\label{L:Hurwitz-Constant}
The $G/N$-Galois covers
\[ \bar\rho_\epsilon:Z_\epsilon/N\longrightarrow \bP^1 \]
induced by $\rho_\epsilon$ are locally constant up to M\"obius transformations of the target.
\end{lem}

\begin{proof}[Proof of Proposition~\ref{P:r3-cover} assuming Lemma~\ref{L:Hurwitz-Constant}]
Work on a sufficiently small local chart $U$ of $\cM$ on which the covering type is constant and the Galois group of the closure is identified with $G$. Let $\cH_G$ denote the corresponding reduced Hurwitz space. Consider the maps
\[ \begin{matrix}
    h:U\longrightarrow \cH_G \\
    (X',\omega')\longmapsto [Z'\to \bP^1]
\end{matrix}  \]
and
\[ \begin{matrix}
    s_H: \cH_G\longrightarrow \cM_{g_X} \\
  [Z'\to \bP^1]\longmapsto [Z'/H]
\end{matrix}  \]
Thus the projection $\pi:U\to\cM_{g_X}$ factors as $\pi=s_H \circ h$. If $N=1$, Lemma~\ref{L:Hurwitz-Constant} implies that $h(X_\epsilon,\omega_\epsilon)$ is locally constant. Since $\pi=s_H\circ h$, this contradicts $d\pi([\beta])\ne0$. Thus $N\ne1$.

It follows that $N=\{1,\tau\}$. Since $\dim V^H=1$, we have $\tau\notin H$. $\tau$ induces an involution on $X$ with quotient $C$. Since $\kappa^*\omega$ is $V$-isotypic, this involution satisfies $\tau^*\omega=-\omega$. Consequently, $\omega^2$ descends to a quadratic differential $q$ on $C$ satisfying $\varpi^*q=\omega^2$. At a ramification point $x$ of $\varpi$, we have $\mathrm{ord}_{\varpi(x)}q=\mathrm{ord}_x\omega-1$. Thus $q$ has at most simple poles. Since $\varpi^*q=\omega^2$ and $\tau^*\omega=-\omega$, $(X,\omega)$ is the holonomy double cover of $(C,q)$. The same argument applies to $\varpi_\epsilon$ for all sufficiently small $\epsilon$.

 It remains to show that at most one branch value of $\rho$ has inertia group $N$. Put $m=\dim V>1$. With the notation of the proof of Lemma~\ref{L:KeyEstimate}, the equivariant Riemann-Hurwitz formulas gives
\[ \sum_i\left(\frac{dc_i}{2}-I_i\right)=d(m-1)-\deg D. \]
Each summand is nonnegative. Since $\tau$ is in the center and $\tau\notin H$, it acts freely on $G/H$. Thus each branch value with inertia group $N$ contributes $\frac{d(m-1)}{2}$ to the sum. Two such branch values would force $D=0$ and $I_i=\frac{dc_i}{2}$ for every remaining inertia generator. Since $I_i<d$ and $V$ is faithful, we would have $c_i=1$. As $V$ is real and faithful, each such generator would have order two and, since $I_i=\frac{d}{2}$, would act freely on $G/H$. Thus $\kappa$ would be unramified and $\mathrm{div}(\kappa^*\omega)=\rho^*D_P$ would be $G$-invariant. Hence $G$ would preserve the line $\bC\kappa^*\omega$, contradicting $m>1$ as in the proof of Lemma~\ref{L:CoversOfP1}.
    
\end{proof}

It remains to prove Lemma~\ref{L:Hurwitz-Constant}. For a local inverse of the Galois cover, consider the ratios of the pullbacks of the forms $g^*\kappa_\epsilon^*\omega_\epsilon$, $g\in G$. A branch value survives in $Z_\epsilon/N$ precisely when continuation around it changes one of these ratios. Thus it suffices to postcompose the covers with M\"obius transformations so that the ratios are independent of $\epsilon$.. Since $\frac{\beta_\epsilon}{\omega_\epsilon}$ is pulled back from the target, \eqref{eq:derivative} below will give the derivative in $\epsilon$ for each of the $G$-translates.

Write $\cX\to\Delta$ for the family of  curves. The maps $f_\epsilon$ give a map of families 
\[\begin{matrix}
    \mathbf{f}:\cX\longrightarrow\Delta\times\bP^1\\
x\in X_\epsilon\longmapsto(\epsilon,f_\epsilon(x))
\end{matrix}
\]
Use the affine coordinate $y$ fixed above on the second factor of this product. 

Let $B\subset\bP^1$ be a disk that is disjoint from the branch values. After shrinking $B$ and $\Delta$, choose a local inverse $s\colon\Delta\times B\to\cX$ of $\mathbf f$. Write $s_\epsilon(y)=s(\epsilon,y)$, so that $f_\epsilon\circ s_\epsilon=\operatorname{id}_B$. For any relative one-form $\xi$, write $\xi_\epsilon$ for its restriction to $X_\epsilon$. The forms $s_\epsilon^*\xi_\epsilon$ are defined on the same disk $B$. Thus, if $s_\epsilon^*\xi_\epsilon=A(\epsilon,y) dy$, then
\[
\frac{d}{d\epsilon}(s_\epsilon^*\xi_\epsilon)=\frac{\partial A}{\partial\epsilon}(\epsilon,y) dy
\]
\begin{lem}\label{L:derivative}
Suppose that there are M\"obius transformations $\psi_\epsilon$ depending holomorphically on $\epsilon$, with $\psi_0=\operatorname{id}$. Put $\widehat f_\epsilon=\psi_\epsilon\circ f_\epsilon$. For each local inverse $s_\epsilon$ of $f_\epsilon$, let $\widehat s_\epsilon=s_\epsilon\circ\psi_\epsilon^{-1}$ be the corresponding local inverse of $\widehat f_\epsilon$. If 
\begin{equation}\label{eq:derivative}
 \frac{d}{d\epsilon}(\widehat s_\epsilon^*\omega_\epsilon)=\widehat s_\epsilon^*\beta_\epsilon 
\end{equation}
holds for every such local inverse, then the $G/N$-covers induced by $\widehat f_\epsilon\circ \kappa_\epsilon$ are locally constant over $\bP^1$.
\end{lem}
\begin{proof}
  Let $\widehat\rho_\epsilon=\widehat f_\epsilon\circ \kappa_\epsilon$. Let $\theta_\e=\kappa_\epsilon^*\omega_\e$ and $\theta_{g,\epsilon}=g^*\theta_\epsilon$ for $g\in G$. On a common unbranched disk $B$, choose a local inverse $t_\epsilon$ of $\widehat\rho_\e$ varying holomorphically with $\epsilon$ and write $t_\epsilon^*\theta_{g,\epsilon}=u_{g,\epsilon}(y) dy$. Since $\kappa_\epsilon\circ g\circ t_\epsilon$ is a local inverse of $\widehat f_\epsilon$, \eqref{eq:derivative} and $\frac{\beta_\e}{\omega_\e}=\frac{1}{f_\e-a_\e}$ give
\[  \partial_\epsilon u_{g,\epsilon}=\frac{1}{\psi_\epsilon^{-1}(y)-a_\epsilon}u_{g,\epsilon} \]

The coefficient is independent of $g$. Hence, for all $g,h\in G$, \[
 \partial_\epsilon\!\left(\frac{u_{g,\epsilon}}{u_{h,\epsilon}}\right)=0 \] as an identity of meromorphic functions on $B$.

    Let $b$ be a branch value of $\widehat\rho_\epsilon$, with inertia generator $\sigma\in G$. Analytic continuation around $b$ replaces $u_{g,\epsilon}$ by $u_{g\sigma,\epsilon}$. The ratios remain unchanged after this continuation if and only if $u_{g\sigma,\epsilon}=\lambda(y)u_{g,\epsilon}$ for all $g\in G$ and some nonzero meromorphic function $\lambda$. Since $\sigma$ has finite order, iterating this equality gives $\lambda^n=1$ for some $n>0$, so $\lambda$ is constant. Hence $\sigma$ acts by a scalar on the span of the $\theta_{g,\epsilon}$. This span is isomorphic to $V$, since $\theta_\epsilon$ is $H$-invariant and $V$-isotypic and $\dim V^H=1$. Thus $\sigma\in N$. The converse is immediate. 

Consequently, a branch value of $\widehat\rho_\epsilon$ remains a branch value of $Z_\epsilon/N\to\bP^1$ if and only if analytic continuation around it changes some ratio $\frac{u_{g,\epsilon}}{u_{h,\epsilon}}$. Since the germs of these ratios on $B$ are independent of $\epsilon$, their analytic continuations along paths avoiding the branch values of both covers agree. Thus the branch locus of the induced $G/N$-cover is independent of $\epsilon$. Since the monodromy along any fixed loop in the complement of the branch locus is locally constant in $\epsilon$, the Riemann existence theorem gives $G/N$-equivariant isomorphisms of the covers identifying the projections of $t_0$ and $t_\epsilon$ to the respective quotients. Under these identifications the ratios agree over $B$ and hence everywhere by analytic continuation.
\end{proof}
It remains to construct transformations satisfying \eqref{eq:derivative}. 

Let $\xi\in E$ and let $\delta\mapsto(X_\delta,\omega_\delta)$ be a holomorphic curve in $\cM$ through $(X,\omega)$ tangent to $[\xi]$ at $\delta=0$. For $x\notin\mathrm{supp}(R_f)$, put $y=f(x)$ and choose a local inverse $s_\delta$ of $f_\delta$ with $s_0(y)=x$. Choose a zero $x^*_\delta\in Z(\omega_\delta)$ varying holomorphically with $\delta$ and a continuous family of paths $\gamma_\delta$ from $x^*_\delta$ to $s_\delta(y)$. Let
\[ \Phi_\xi(x):=\int_{\gamma_0}\xi-\left.\frac{d}{d\delta}\right|_{\delta=0}\int_{\gamma_\delta}\omega_\delta \]
It is not hard to see that this definition is independent of the choice of $\gamma_\delta$ and $x^*_\delta$. Differentiating with respect to $y$, we obtain
\begin{equation}\label{eq:Phi-Derivative}
\left.\frac{d}{d\delta}\right|_{\delta=0}(s_\delta^*\omega_\delta)=s_0^*\xi-d(s_0^*\Phi_\xi)
\end{equation}

In particular, applying \eqref{eq:Phi-Derivative} at each point of the integral curve chosen above with $\xi=\beta_\epsilon$, we obtain
\[ \frac{d}{d\epsilon}(s_\epsilon^*\omega_\epsilon)=s_\epsilon^*\beta_\epsilon-d(s_\epsilon^*\Phi_{\beta_\epsilon}) \]

On lifting to $Z_\epsilon$, differentiation at fixed $y$ commutes with $G$, since $G$ permutes the local inverse branches of $\rho_\epsilon$ independently of $\epsilon$.

\begin{lem}\label{L:o-Phi}
   The function $\Phi_\beta$ extends to a section of $\cO_X(R_f-f^*D_P)$. Moreover, $\kappa^*\Phi_\beta$ is $V$-isotypic.
\end{lem}

\begin{proof}
    First suppose that $x\in f^{-1}(\mathrm{supp} D_P)$. Write $n=e_x(f),l=\mathrm{mult}_{f(x)}( D_P),b=\mathrm{mult}_x(D)$, where $D$ is the base locus of $E$. Then $M_x:=\mathrm{ord}_x(\omega)=b+nl$. Choose a local coordinate $z$ around $x$ and a local trivialization such that $f$ can be expressed as $f(x)+z^n$ and the corresponding zero of $\omega_\e$ is at $z=0$. Then the local expression for $\Phi_{\beta}$ becomes 
\[\Phi_\beta(z) =\int_0^z\beta-
\left.\frac{d}{d\epsilon}\right|_{\epsilon=0} \int_0^{z_\epsilon}\omega_\epsilon
\]
where $f_\epsilon(z_\epsilon)=f(z)$ and $z_0=z$. Since the stratum is fixed, we can write $\omega_\epsilon=z^{M_x}h_\epsilon(z)dz$ with $h_\epsilon(0)\ne0$. Thus $\int_0^z\omega_\epsilon=z^{M_x+1}H_\epsilon(z)$ for some holomorphic function $H_\epsilon$ with $H_\epsilon(0)\ne0$. Differentiating $f_\epsilon(z_\epsilon)=f(z)$ gives
\[ \left.\frac{dz_\epsilon}{d\epsilon}\right|_{\epsilon=0}=-\frac{1}{nz^{n-1}}\left.\frac{\partial f_\epsilon(z)}{\partial\epsilon}\right|_{\epsilon=0}. \]
It follows that $\mathrm{ord}_0\left(\left.\frac{d}{d\epsilon}\right|_{\epsilon=0}\int_0^{z_\epsilon}\omega_\epsilon\right)\geq M_x+1-n$. Since $\mathrm{ord}_x(\beta)\geq M_x-n$, we also have $\mathrm{ord}_0\left(\int_0^z\beta\right)\geq M_x-n+1$. Combining these estimates, we obtain that
\[
\begin{aligned}
   \mathrm{ord}_x(\Phi_\beta)& \geq M_x-n+1 \\
 &=b+nl-n+1 \\
 &\geq nl-(n-1) \\
 & =\mathrm{ord}_x(f^* D_P)-\mathrm{ord}_x(R_f) 
\end{aligned}
\]
If $x\not\in f^{-1}(\mathrm{supp} D_P)$, then $\mathrm{ord}_x(f^* D_P)=0$ and a similar computation shows $\mathrm{ord}_x(\Phi_\beta)\geq -\mathrm{ord}_x(R_f)=\mathrm{ord}_x(f^* D_P)-\mathrm{ord}_x(R_f)$.

It remains to show that $\kappa^*\Phi_\beta$ is $V$-isotypic. Since the pullbacks of $\omega_\epsilon$ and $\beta_\epsilon$ are $V$-isotypic, so is $d(\kappa^*\Phi_\beta)$. As differentiation is $G$-equivariant, the component of $\kappa^*\Phi_\beta$ outside the $V$-isotypic component is constant. But $\kappa^*\Phi_\beta$ vanishes on every fiber above $\mathrm{supp} (D_P)$. Averaging over $G$ on such a fiber shows that this constant is zero.
\end{proof}

\begin{lem}\label{L:MobiusTrans}
    There is a unique holomorphic vector field $v_\beta$ on $\bP^1$ such that 
    \[\Phi_\beta df=\omega \otimes f^*v_\beta\]
\end{lem}
\begin{proof}
If $\Phi_\beta=0$, the claim is immediate with $v_\beta=0$. In the following computation, $df$ denotes the meromorphic differential $d(y\circ f)$. Let $\Omega\in E$ correspond to the constant polynomial $1$.  Consider the meromorphic differential $\alpha:=\frac{\Omega}{\omega}\Phi_\beta df$. Lemma~\ref{L:o-Phi} gives 
  \[ \operatorname{div}(\alpha)=(r-1)f^*(\infty)-f^*D_P+R_f-2f^*(\infty)+\operatorname{div}(\Phi_\beta) \geq (r-3)f^*(\infty)\]
Thus both $\alpha$ and $f^{r-3}\alpha$ are holomorphic. Since $\kappa^*(\frac{\Omega}{\omega}df)$ and  $\kappa^*(f^{r-3}\frac{\Omega}{\omega}df)$ are $G$ invariant, we have that $\kappa^*\alpha$ and $\kappa^*(f^{r-3}\alpha)$ are $V$-isotypic. Hence $\alpha$ and $f^{r-3}\alpha$ are both in $F$, which is also $E$ by proposition~\ref{P:ContractivitySaturation}.

Write $\alpha=R(f)\Omega$ for some polynomial $R$. Since $f^{r-3}\alpha\in E$, we have that $\deg R\leq 2$. Let $v_\beta=R(y)\partial_y$, which is the desired holomorphic vector field. Then $\Phi_\beta df=\omega \otimes f^*v_\beta$.

\end{proof}
\begin{proof}[Proof of Lemma~\ref{L:Hurwitz-Constant}]
   Applying Lemma~\ref{L:MobiusTrans} at each point of the integral curve, set $v_\epsilon:=v_{\beta_\epsilon}$. On each local inverse branch $s_\epsilon$ of $f_\epsilon$, we have
    \[s_\epsilon^*\Phi_{\beta_\epsilon}=\iota_{v_\epsilon}(s_\epsilon^*\omega_\epsilon) \]

    Let $\phi_\epsilon$ be the flow of the time-dependent vector field $v_\epsilon$, with $\phi_0=\operatorname{id}$. And let $\psi_\epsilon=\phi_\epsilon^{-1}$. By Cartan's formula, we have that
    \[ 
    \begin{aligned}
          \frac{d}{d\epsilon}(\widehat s_\epsilon^*\omega_\epsilon)&=\phi_\epsilon^*(   \frac{d}{d\epsilon}(s_\epsilon^*\omega_\epsilon)+\cL_{v_\epsilon}(s_\epsilon^*\omega_\epsilon))\\
          &=\phi_\epsilon^*(s_\epsilon^*\beta_\epsilon-d(s_\epsilon^*\Phi_{\beta_\epsilon}) +d\iota_{v_\epsilon}(s_\epsilon^*\omega_\epsilon)) \\
          &= \phi_\epsilon^*(s_\epsilon^*\beta_\epsilon)\\
          &=\widehat s_\epsilon^*\beta_\epsilon
    \end{aligned}
    \]
The claim follows from Lemma~\ref{L:derivative}.
\end{proof}

\begin{lem}\label{L:MovingBranch}
Suppose that $k=0$. Then $\epsilon\mapsto\psi_\epsilon(a_\epsilon)$ is nonconstant. Moreover, for all sufficiently small $\epsilon$, we have $\mathrm{div}(s_{\omega_\epsilon})=(r-1)[a_\epsilon]$ and the inertia group of $\rho_\epsilon$ over $a_\epsilon$ is $N$.
\end{lem}
\begin{proof}

Use the M\"obius transformations $\psi_\epsilon$ constructed in the proof of Lemma~\ref{L:Hurwitz-Constant}, so that \eqref{eq:derivative} holds. Taking the quotient by $HN/N$ identifies $C_\epsilon$ with $C$ and $\psi_\epsilon\circ\bar f_\epsilon$ with a fixed map $\bar f:C\to\bP^1$. Thus $\widehat f_\epsilon=\bar f\circ\varpi_\epsilon$. Let $q_\epsilon$ be the quadratic differential on $C$ satisfying $\varpi_\epsilon^*q_\epsilon=\omega_\epsilon^2$.

On a common unbranched disk of the covers, lift a fixed local inverse $t$ of $\bar f$ to a local inverse $\widehat s_\epsilon$ of $\widehat f_\epsilon$. Differentiating $ t^*q_\epsilon=(\widehat s_\epsilon^*\omega_\epsilon)^2$ and applying \eqref{eq:derivative} gives, by meromorphic continuation,
\begin{equation}\label{eq:q-derivative}
    \frac{d}{d\epsilon}q_\epsilon=\frac{2q_\epsilon}{\psi_\epsilon^{-1}\circ\bar f-a_\epsilon}
\end{equation}

The branch locus of $\varpi_\epsilon$ can't be constant, since there are only finitely many double covers of $C$ with a given branch locus and $d\pi([\beta])\ne0$. Let $c_\epsilon$ be a nonconstant branch value of $\varpi_\epsilon$ varying holomorphically with $\epsilon$. 

We claim that $\bar f(c_\epsilon)=\psi_\epsilon(a_\epsilon)$. Otherwise, near some $(\epsilon_0,c_{\epsilon_0})$, the coefficient of $q_\epsilon$ in the right hand of \eqref{eq:q-derivative} is holomorphic. \eqref{eq:q-derivative} shows that $\frac{q_\epsilon}{q_{\epsilon_0}}$ is just a nonvanishing holomorphic function in a neighborhood of $c_{\epsilon_0}$. This contradicts the fact that $c_\epsilon$ is nonconstant.

Thus $\psi_\epsilon(a_\epsilon)$ is a nonconstant branch value of $\psi_\epsilon\circ\rho_\epsilon$. For general $\epsilon$, $\psi_\epsilon(a_\epsilon)$ lies outside the branch locus of the fixed $G/N$-cover. Hence the inertia group of $\rho_\epsilon$ over $a_\epsilon$ is a nontrivial subgroup of $N$ and therefore equals $N$. Since the covering type is constant and $N$ is normal in $G$, this holds for all sufficiently small $\epsilon$.

Since $a\in\mathrm{supp}(D_P)$ was arbitrary, Proposition~\ref{P:r3-cover} gives $D_P=(r-1)[a]$. The assertion about $s_{\omega_\epsilon}$ follows from the fact that the zero multiplicities are locally constant.
\end{proof}
\begin{proof}[Proof of Theorem~\ref{T:PositiveFibersFromHigherRank}]
Suppose that $k=0$. Since the $G$-translates of $\kappa^*\omega$ span a copy of $V$ and $\dim V>1$, there is some $g\in G$ such that $w:=\frac{g^*\kappa^*\omega}{\kappa^*\omega}$ is a nonconstant meromorphic function on $Z/N$. By the proof of Lemma~\ref{L:derivative}, $w$ is independent of $\epsilon$ under the identifications of the $G/N$-covers. Since $w$ has only finitely many poles and critical points and $\psi_\epsilon(a_\epsilon)$ is nonconstant by Lemma~\ref{L:MovingBranch}, we may assume, after replacing $(X,\omega)$ by a nearby point of the integral curve, that $w$ has neither poles nor critical points over $a$.

By Lemma~\ref{L:MovingBranch}, $D_P=(r-1)[a]$ and the inertia group over $a$ is $N$. Set $\xi:=\frac{\omega}{(f-a)^2}$. Since $r\geq3$, $\xi\in E$ and hence $[\xi]\in T_{(X,\omega)}\cM$ by Filip \cite[Theorem 4.2]{Fi1}. Choose a holomorphic curve $\delta\mapsto(X_\delta,\omega_\delta)$ in $\cM$ through $(X,\omega)$ tangent to $[\xi]$ at $\delta=0$ and define $\Phi_\xi$ as above.

Write $df=d(y\circ f)$. Since the ramification index over $a$ is two and $\tau^*\omega=-\omega$, a computation similar to that in the proof of Lemma~\ref{L:o-Phi} gives
\[ \mathrm{ord}_x\left(\Phi_\xi-\frac{2}{2r-5}\frac{\beta}{df}\right)\geq 2r-3 \]
for every $x\in f^{-1}(a)$. Applying the remaining arguments in the proofs of Lemmas~\ref{L:o-Phi} and~\ref{L:MobiusTrans} to this difference, we obtain $\Phi_\xi df=v(f)\omega$, where $v(y)-\frac{2}{(2r-5)(y-a)}$ is a polynomial.

Let $\kappa_\delta:Z_\delta\to X_\delta$ be the corresponding quotient maps, set $\rho_\delta=f_\delta\circ\kappa_\delta$ and let $\bar\rho_\delta:Z_\delta/N\to\bP^1$ be the induced covers. Since both $\kappa_\delta^*\omega_\delta$ and $g^*\kappa_\delta^*\omega_\delta$ are anti-invariant under $\tau$, their ratio $w_\delta:=\frac{g^*\kappa_\delta^*\omega_\delta}{\kappa_\delta^*\omega_\delta}$ descends to $Z_\delta/N$. As $\bar\rho_0$ is unramified over $a$, we may choose a local inverse $\bar t_\delta$ of $\bar\rho_\delta$ on a fixed disk about $a$ varying holomorphically with $\delta$.

Let $\widetilde x\in\rho^{-1}(a)$. Since $\tau\notin H$, both $\kappa$ and $\kappa\circ g$ are unramified at $\widetilde x$. Since the stratum is fixed, the zeros of both forms at $\widetilde x$ vary holomorphically with constant multiplicities. By anti-invariance, both zeros are fixed by $\tau$. Since the fixed points of $\tau$ are simple, these zeros coincide for all sufficiently small $\delta$. Thus $\bar t_\delta^*w_\delta$ is holomorphic in $(\delta,y)$ since $w$ has no poles over $a$.

Let $B$ be a disk in the domain of $\bar t_\delta$ disjoint from the branch values of $\rho_\delta$ for all sufficiently small $\delta$. On $B$, lift $\bar t_\delta$ to a local inverse $t_\delta$ of $\rho_\delta$ varying holomorphically with $\delta$. Applying \eqref{eq:Phi-Derivative} for $\Phi_\xi$ to $\kappa_\delta\circ g\circ t_\delta$ and $\kappa_\delta\circ t_\delta$ and differentiating the ratio of the pullbacks of $\omega_\delta$ gives, by meromorphic continuation,
\[ \left.\frac{d}{d\delta}\right|_{\delta=0}(\bar t_\delta^*w_\delta)=-v(y)\frac{d}{dy}(\bar t_0^*w) \]
The left-hand side is holomorphic at $a$, but the right-hand side has a simple pole since $w$ has no critical points over $a$, a contradiction!
\end{proof}

\section{Positive fiber dimension}

Throughout this section we will suppose that $\cM$ is a contractive rank $r$ orbit closure with fiber dimension $k > 0$. In particular, this means that some of the zeros are supported on the fiber over a point on $Y = \bP^1$ that can be freely moved while fixing the locations of the branch point. We refer to this point as the \emph{moveable point} and its fiber in $X$ as the \emph{moveable fiber}. The main theorem in this section is the following.

\begin{thm}\label{T:PostiveFiber}
The only primitive contractive invariant subvarieties of rank at least two and with positive fiber dimension are found in loci of holonomy covers of loci in $\cQ(2^4)$ and $\cQ(2^3, -1^2)$. For both strata there is at most one nontrivial invariant subvariety of rank at least two.
\end{thm}

\begin{lem}\label{L:UnderstandingFibers}
If $k=1$, then all elements of inertia are hyperplane reflections and so $G$ is Coxeter. All zeros are supported on the moveable fiber. Moreover, $|\sigma| = 2r+2\dim(V)$ and $2g_X -2 = |G/H|(r-1)$
\end{lem}
\begin{proof}
The claims about the inertia, monodromy group, and zeros are found in Lemma \ref{L:CoxeterAndHyperplane}. They imply that $\deg(D) = 0$, so the equation for $2g_X-2$ follows from Lemma \ref{L:LineBundle}. For the number of inertia elements, by equivariant Riemann-Hurwitz (see \cite[Section 2]{Apisa2023}),
\[ 2r = (|\sigma|-2)\dim V - |\sigma|(\dim V - 1) \quad \text{i.e.} \quad |\sigma| = 2r+2\dim V. \]
\end{proof}

Given an element $\sigma_i$ of inertia, let $F_K(\sigma_i)$ be the number of fixed points that $\sigma_i$ has on $G/K$ for $K \leq G$. Call $\frac{F_K(\sigma_i)}{|G/K|}$ the \emph{$(G/K)$ fixed-point percent}.

\begin{lem}\label{L:FixedPointEstimate}
For the hyperplane reflections in monodromy, the average $(G/K)$ fixed point percent for maximal parabolic subgroups $K$ is maximized at $K=H$ by $\frac{\dim V - 1}{\dim V + r}$. 
\end{lem}
\begin{proof}
Let $m = \dim V$. By Lemma \ref{L:UnderstandingFibers}, $2r+2m = |\sigma|$. For each maximal parabolic subgroup $K$ of $G$, let $g_K$ be the genus of $X_K := Z/K$. Consider the map $f_K: Z/K \ra Z/G = \bP^1$. We describe this map now. Let $(X, \omega) \in \cM$ and let $q: Z \ra X$ and $p: Z \ra Z/G = \bP^1$ be the quotient maps. Then $H^{1,0}(Z)[V]^H$ is spanned by $\omega, (f_1 \circ p)  \omega, \hdots, (f_{r-1} \circ p)\omega$. The map to $\bP^{r-1}$ is therefore given by $[1:f_1 \circ p: \hdots: f_{r-1} \circ p]$. Since $\dim V^K = 1$ by assumption, let $\omega_K$ be the $K$-average of $\omega$ (it may be necessary to translate $\omega$ by some $g \in G$ first to ensure that the average is nonzero). It follows that $H^{1,0}(Z)[V]^K$ is spanned by $\omega_K, (f_1 \circ p)  \omega_K, \hdots, (f_{r-1} \circ p)\omega_K$. So the linear system associated to this subspace of $H^{1,0}(Z)[V]^K \subseteq H^{1,0}(X_K)$ gives the map to $\bP^1 \subseteq \bP^{r-1}$ corresponding to $Z/K \ra Z/G$. Let $D_K$ be the base locus of this subspace. Then,
\[ (r-1)|G/K| \leq (r-1)|G/K| + \deg(D_K) = 2g_K - 2 = -2|G/K| + \sum_i \frac{|G/K| - F_K(\sigma_i)}{2}.\]
So,
\[ (r-1) \leq -2 + (r+m)-\sum_i \frac{F_K(\sigma_i)}{2|G/K|}.\]
So
\[ \frac{1}{2r+2m} \sum_i \frac{F_K(\sigma_i)}{|G/K|} \leq \frac{m-1}{m+r}.\]
By Lemma \ref{L:UnderstandingFibers}, $D_H = 0$, so equality holds in that case.
\end{proof}

\begin{prop}\label{P:PositiveFiber}
The nontrivial rank two contractive invariant subvarieties with positive fiber dimension are listed in Theorem \ref{T:HHLikePositiveFiberDimension}.
\end{prop}
\begin{proof}
We will systematically rule out the classical groups, excluding dihedral groups. These are $A_m, B_m, D_m$. The first two are the full symmetry group of the simplex and octahedron in $\bR^m$ with $D_m$ and index $2$ subgroup of $B_m$. The point stabilizer of a vertex of one of these polyhedra is a maximal parabolic subgroup $K$. 

The simplex in $\bR^m$ has $m+1$ vertices and the action of $A_m$ on them exhibits an isomorphism $A_m \cong \mathrm{Sym}(m+1)$ that sends hyperplane reflections to transpositions. By Lemma \ref{L:FixedPointEstimate}, $\frac{m-1}{m+1} \leq \frac{m-1}{m+2}$, which fails for $m > 1$.

The octahedron in $\bR^m$ has $2m$ vertices and there are two conjugacy classes of hyperplane reflections in $B_m$. One, called \emph{short}, fixes $2m-2$ points and the other, called \emph{long}, fixes $2m-4$. $D_m$ only contains the long reflections and is generated by them. So the average $(G/K)$ fixed point percent is at least $\frac{2m-4}{2m} \leq \frac{m-1}{m+2}$, i.e. $m^2-4 \leq m^2 - m$, which gives $m \leq 4$. This inequality is strict for $B_m$, so $m \leq 3$ in that case. There is an accidental isomorphism of $D_3 = A_3$, so the two possibilities are $D_4$ and $B_3$. 

In the case of $B_3$, the maximal parabolics correspond to the action on vertices, edges, and faces of the octahedron in $\bR^3$. By Lemma \ref{L:FixedPointEstimate}, since the inequality can only be sharp for the action on vertices or faces and there are $10$ elements of inertia which must be $2$ short reflections and $8$ long ones. It follows that $\cM$, if it exists, is contained in the locus of holonomy covers of a locus in $\cQ(2^3, -1^2)$ (for the vertex action) or $\cQ(2^4)$ (for the face action). We have that $\cM$ is rank $2$ and rel at least $3$ (as in the proof of Lemma \ref{L:CoxeterAndHyperplane}), so it is trivial in the $\cQ(2^3, -1^2)$ case and we discard it. So we concentrate on the face action. Since $B_3 = \bZ/2 \times \mathrm{Sym}(4)$, where $\bZ/2$ is generated by $-I$ and $\mathrm{Sym}(4)$ consists of orientation preserving symmetries, we remark that the two conjugacy classes of hyperplane reflections are $(-1, t)$ where $t$ is either a single (long) or double transpositions (short). By Wajnryb \cite{Waj96}, there is one braid group orbit of such monodromy. Moreover, for the generic element of $\cM$, letting $(W,q) \in \cQ(2^4)$ be the quadratic differential whose holonomy double cover is $(X, \omega)$ and letting $g: W \ra \bP^1$ be the map through which $f$ factors, we see that $g$ has a point with ramification profile $(2,2)$. The corresponding element $(W, q')$ belongs to $\cQ(4,4)$. Therefore, we see that $\cM$ is contained in the locus of surfaces $(W, q)$ where there is a quadratic differential $q'$ so that $(W, q') \in \cQ(4,4)$ and so $(W, q)$ has the same holonomy homomorphism as $(W, q')$. We will see in Section \ref{S:B3} that is a $2$-dimensional punctured $\bP^1$-bundle over $\bP(\cQ(4,4))$ and therefore must equal $\cM$ for dimension reasons. 

In the case of $D_4$, the maximal parabolic actions (up to autommorphisms of $G$) correspond to the action on vertices and edges of the octahedron. By Lemma \ref{L:FixedPointEstimate}, since the inequality can only be sharp for the action on vertices, $H = K$ and there are $12$ elements of inertia. So $\cM$ is a locus of holonomy covers of $\cQ(2^4)$. We have that $\cM$ is rank $2$ and rel at least $4$ (as in the proof of Lemma \ref{L:CoxeterAndHyperplane}), so it is trivial and we discard this case. 

We turn now to the case that $G$ is dihedral of order $2N$. Since $H$ is a nontrivial stabilizer of a line in $\bR^2$, it follows that $|H| = 2$ and $G/H$ can be identified with vertices of the regular $N$-gon. Since $2g_X - 2 = |G/H| = N$, it follows that $N$ is even. Since $\cM$ is nontrivial, whereas all rank two orbit closures in genus less than four are trivial, it follows that $N \geq 6$. Since $N$ is even, reflections fix either $0$ or $2$ if $N$ is even. Let $a$ and $b$ be the number of elements of each kind in $\sigma$ and notice that $a+b = 8$ and that $\frac{2b}{8N} = \frac{1}{4}$. Since the elements of $\sigma$ generate $G$, $a > 0$ and $b = N = 6$. Moreover, $\cM$ is in a locus of holonomy double covers of a locus in $\cQ(2^3, -1^2)$. This is the locus discovered by Eskin-McMullen-Mukamel-Wright by \cite[Theorem B.1, Corollary B.2]{EMMW}

Finally, by referring to a table of maximal parabolic subgroups of the six sporadic Coxeter groups and the fixed point counts for the actions of their hyperplane reflections (see \cite[Section~2.4 and Appendix~A]{GeckPfeiffer}) we see that each of the remaining sporadics either have a maximal parabolic that violates the inequality in Lemma \ref{L:FixedPointEstimate} or fails to have a generating set whose product is the identity and a maximal parabolic subgroup that realizes the equality case. 
\end{proof}

\begin{proof}[Proof of Theorem \ref{T:PostiveFiber}:] For rank at least three this is Corollary \ref{C:PositiveFiber} and for rank two this is Proposition \ref{P:PositiveFiber}.
\end{proof}

\section{Positive quadratic fiber dimension}\label{S:PositiveQuadraticFiberDimension}

We now turn to primitive nontrivial contractive invariant subvarieties $\cM$ that are holonomy covers of an invariant subvariety $\cN$ in a stratum of quadratic differentials that are not squares of abelian differentials. The primitivity and nontriviality assumptions imply that $\dim(V) > 1$. Let $k_q$ be the number of moveable fibers on the surfaces in $\cN$. 

In light of Corollary \ref{C:PositiveFiber}, we may suppose that $\cM$ has rank two. Throughout we will let $(X, \omega) \in \cM$ be a holonomy cover of $(W, q) \in \cN$. The preimage in $W$ of a moveable point on $Y = \bP^1$ could have all even order singularities in its preimage, all odd order singularities, or be mixed. The first case has already been classified in the previous section. We will show that the mixed case does not occur. 

\begin{prop}\label{P:MixedParity}
Moveable fibers do not have mixed parity singularities.
\end{prop}
\begin{proof}
Suppose not. We have a chain of maps $Z \ra X \ra W \ra Y := \bP^1$ corresponding to the inclusion of subgroups $1 < H < K \leq G$.  

Fix $b \in \bP^1$ that is not a branch point of $X \ra \bP^1$. Let $G/H$ be its preimage in $X$. Choosing $v_0 \in V$ that is stabilized by $H$, we see that $G/H$ can be identified with $G \cdot v_0$. The holonomy involution acts on $g \cdot v_0$ by sending it to $-g \cdot v_0$. So write $G \cdot v_0 = \bigcup_i \{\pm v_i\}$. Let $A$ be the elements of $G$ that preserve (setwise) each doubleton in this union. By assumption, the monodromy of loop around a moveable point on $\bP^1$ with mixed parity singularities in its fiber belongs to $A$ and does not equal $\pm I$. Since $A$ is a normal subgroup this shows that $A$ has at least two elements. For each doubleton $\{\pm v_i\}$, there is a character $\chi_i: A \ra \bZ/2$ that sends $a$ to $\frac{a \cdot v_i}{v_i}$. 

Set $V' := \{v \in V: a \cdot v = \chi_0(a) v \text{ for all $a \in A$} \}$. The stabilizer $J$ of $V'$ in $G$ is the set of elements for which $\chi_0(g^{-1}ag) = \chi_0(a)$ for all $a \in A$. Since $\chi_0$ is $\bZ/2$-valued, $J$ is precisely the set of elements that preserve its kernel, i.e. the normalizer of $A \cap H$. Note that $\dim (V')^H = 1$. Identifying $G/J$ with the $G$-orbit of the character $\chi_0$ and writing $\chi_{gJ}(a) = \chi_0(g^{-1}ag)$ and $V_{gJ} := \{v \in V: a \cdot v = \chi_{gJ}(a) v \text{ for all $a \in A$} \}$, we have $V = \bigoplus_{gJ \in G/J} V_{gJ} = \mathrm{Ind}_J^G(V')$. By Proposition \ref{P:Technical}, $\dim(V') = 1$ and so $V' = \bC \cdot v_0$ and $J = K$. 

In particular, letting $\chi: K \ra K/H \cong \bZ/2 = \{\pm 1\}$ be the sign homomorphism, $V = \mathrm{Ind}_K^G(\chi)$. So $V$ is precisely the subspace of $\bR[G/H]$ that is anti-invariant under the action of $K/H$. So if $H^1(X)^-$ is the anti-invariant part of cohomology for the holonomy involution, $H^1(X)^- = p(T_{(X, \omega)} \cM)$. Let $\cQ$ be the stratum of quadratic differentials containing $\cN$. Let $g$ be the genus of the surfaces it contains and $m_{odd}$ the number of odd order singularities, including poles. Since $\cM$ and hence $\cQ$ is rank two, it follows that $g + \frac{m_{odd}}{2}-1 = 2$. If $g = 0$, then $\cM$ is rank $2$ in a genus $2$ stratum and hence the full stratum. If $g = 1$, then $\cM$ is trivial by \cite{ANW, AN, AN2}. So $(g, m_{odd}) = (2,2)$. The moveable fiber contains only zeros and, on $W$, by assumption, they must contain both even and odd order zeros. Since $\cQ(2,1,1)$ is a double cover of $\cQ(1,0,-1^5)$, if $\cN$ were contained therein, then $\cM$ would not be primitive. So $\cQ$ contains exactly one pole and exactly one odd order zero, which is found on the moveable fiber. The possible zero sets are $(2,3), (2,2,1), (4,1)$. 

In the case of $\cQ(2,3,-1)$, write the divisor as $2p+3q-z$. By assumption, for surfaces in $\cN$, $p$ and $q$ are fibers of a double cover to $\bP^1$ and hence exchanged by the hyperelliptic involution. Therefore, $2p+2q$ is the divisor of a quadratic differential and hence $q-z$ is principal, a contradiction. 

In the case of $\cQ(4,1,-1)$, write the divisor as $4p+q-z$. By assumption, $p$ and $q$ are exchanged by the hyperelliptic involution and so $2p+2q$ is also the divisor of a quadratic differential. Therefore, $2p-q-z$ is principal, which implies that $p$ is fixed by the hyperelliptic involution, contradicting the fact that it is exchanged by the involution with $q \ne p$.

Likewise, in the case of $\cQ(2,2,1,-1)$, write the divisor as $2w+2p+q-z$. If $p$ and $q$ are fibers of a double cover to $\bP^1$, then $2p+2q$ is the divisor of a quadratic differential and so $2w-q-z$ is principal, implying that $w$ is a Weierstrass point. So $2w+p+q$ is the divisor of a quadratic differential implying that $p-z$ is principal, a contradiction. The remaining case is that there is a degree $3$ map to $\bP^1$ that has fiber $\{w,p,q\}$. 

We must show that $\cN = \cQ(2,2,1,-1)$. Retain the notation of the previous proof. We begin by moving the moving zeros so that a double zero, say $p$, collides with the pole and thereby takes us to a point in $\cQ(2,1,1)$. (Necessarily we end up here since the degree three map becomes degree two and hence the quotient by the hyperelliptic involution in the limit.) Moving $p$ in a loop around $z$ lifts to a half Dehn twist in the disk around the preimages of $p$ and $z$. In particular, this fixes all curves in the complement of the disk and exchanges the two preimages of $p$. Letting $(X, \omega')$ be the resulting holomorphic $1$-form. By flatness, $\omega - \omega' \in T_{(X, \omega)} \cM$. This is a rel class supported on the two preimages of $p$. The same argument applies to $w$, the other double zero, and so $\cM$ has rank two rel two as required.
\end{proof}

Suppose now that there is a branch point of $X \ra \bP^1$ with inertia $-I$.

\begin{lem}
The monodromy group $G$ is Coxeter, one element of inertia is $-I$, and all others are hyperplane reflections.
\end{lem}
\begin{proof}
Move the free point $u$ on $\bP^1$ into a branch point $b$ corresponding to $\sigma_i$. This passes to a codimension one subset of the locus. Since we have collided together two odd order zeros, rank must drop and hence the collision causes rank to decrease by one and rel to increase by one. 

Let $D$ be a small disk around $b$ that contains $u$ and let $\gamma$ be the unique arc (up to homotopy rel endpoints) between them. Let $\Gamma$ be the preimage of $\gamma$ on $Z$. Let $U$ be the preimage of $D$. Let $W$ be its complement. The number of components that $U$ has is the size of $G/\langle s, z \rangle$ where $s$ is the inertia of $b$ and $z = -I$. The number of components that $W$ has is the size of $G/G_W$ where $G_W$ is the subgroup generated by $sz$ and all inertia other than $s$ and $z$. Since $\langle G_W, z \rangle = G$, it follows that $W$ has at most two components. The following sequence is an exact sequence of $G$-equivariant maps.
\[ 0 \ra H_1(U) \ra \bC[G] \ra \bC[G/\langle s \rangle] \oplus \bC[G/\langle z \rangle] \ra \bC[G/\langle s, z \rangle] \ra 0 \]
Taking $V$-isotypic components, the multiplicity with which $V$ appears in $H_1(U)$ is $\dim V - \dim V^s - \dim V^z + \dim V^{\langle s, z \rangle} = \codim \mathrm{Fix}_s(V)$. 

Note that $H_2(Z, U) = H_2(Z/U) = H_0(W)$, which is one or two-dimensional. As a $G$-representation, this is a sum of trivial and sign representations. Therefore, we have a long exact sequence of $G$-equivariant maps, 
\[ 0 \ra H_2(Z) \ra H_2(Z, U) \ra H_1(U) \ra H_1(Z) \ra \hdots \]
and hence we see, taking $V$-isotypic components, that the $V$-isotypic component of $H_1(U)$ injects into $H_1(Z)$ provided that $\dim V > 1$. 

Taking $H$-invariants and letting $[V]$ denote the $V$-isotypic component, we see that $H_1(U)[V]^H$ are vanishing cycles of our degeneration, each of which is a Poincare dual of an element of $p(T\cM)$. Therefore, the codimension of our degeneration is at least $\codim \mathrm{Fix}_s(V)$. So we have that $\mathrm{Fix}_s(V)$. This shows that all elements of inertia apart from $z$ are hyperplane reflections and hence that $G$ is Coxeter. 
\end{proof}

\begin{lem}\label{L:EvaluationAndIsotypy}
Let $b$ be a (non-moveable) branch point on $\bP^1$ and let $R_b$ be its full preimage on $Z$. Fix a local coordinate $z$ near $b$ that we lift to a neighborhood of $R_b$. Then there is a short exact sequence of sheaves
\[ 0 \ra K_Z(-R_b) \ra K_Z \ra K_Z |_{R_b} \ra 0 \]
The associated long exact sequence becomes short exact after taking isotypic components and yields the $G$-equivariant maps,
\[ 0 \ra H^0(K_Z(-R_b))[V] \ra H^0(K_Z)[V] \ra \mathrm{Ind}_{\langle s \rangle}^G(\chi_{sign})[V] \ra 0. \]
Since the middle term is isomorphic to $V^2$ and the final term is isomorphic to $V$, $H^0(K_Z(-R_b))[V] = V$. 
\end{lem}
\begin{proof}
The long exact sequence is 
\[ 0 \ra H^0(K_Z(-R_b))[V] \ra H^0(K_Z)[V] \ra H^0(K_Z|_{R_b}) \ra H^1(K_Z(-R_b)) \ra \hdots. \]
We note that $H^0(\cO_Z|_{R_b}) = \bC[G/\langle s \rangle] = \mathrm{Ind}_{\langle s \rangle}^G(\chi_{triv})$. This can be seen by using $G$ to push around the function that evaluates to $1$ on the preimage of $b$ that is fixed by $s$ and sends all other preimages of $b$ to $0$. If we instead push around that function times $dz$ we get that  $H^0(K_Z|_{R_b}) = \mathrm{Ind}_{\langle s \rangle}^G(\chi_{sign})$. Frobenius reciprocity implies that $V$ has multiplicity $1$ in this representation. By Serre duality, $H^1(K_Z(-R_b)) = H^0(\cO(R_b))$. In the $V$-isotypic component, the central involution in $G$ acts by $-I$ and so the preimage $R_c$ of the moveable fiber vanishes. So $H^1(K_Z(-R_b))$ is contained in the dual of $H^0(\cO(R_b - R_c))$. This is a degree zero line bundle and hence its space of sections can be at most one-dimensional. This is too small to have a nonzero $V$-isotypic component since our nontriviality assumption implies that $\dim(V) > 1$. 
\end{proof}

\begin{cor}\label{C:QuadDIsZero}
Let $b$ be a (non-moveable) branch point on $\bP^1$. Its preimage on the quadratic differential consists of poles or marked points, but not zeros. In particular $D = 0$. 
\end{cor}
\begin{proof}
Let $\omega$ be the holonomy double cover of our quadratic differential and not that $\eta := \frac{\omega}{f - \lambda}$ is another element of $p(T\cM)$ where $\lambda \in \bP^1$ is the image of the moveable fiber. Note that the positive quadratic fiber dimension hypothesis implies that the moveable fiber (at the level of the quadratic differential) has no poles. Let $p: Z \ra X$ be the quotient (by $H$) map. The $V$-isotypic component of $H^{1,0}(Z)$ is generated as a $\bC[G]$-module by $p^*\omega$ and $p^* (b-\lambda)\eta$ and both have the same evaluation on $R_b$. By Lemma \ref{L:EvaluationAndIsotypy} it follows that $\bC[G]$-submodule of $H^{1,0}(Z)$ generated by $p^*\omega$, which we'll refer to as $V$, is isomorphic to the copy of $V$ in $\mathrm{Ind}_{\langle s \rangle}^G(\chi_{sign})$ via the evaluation map. Let $\wt{b}$ be a lift of $b$ to $Z$ that is fixed by a hyperplane reflection $s$. In local coordinates $z$ at $\wt{b}$, $s$ acts by sending $z$ to $-z$. So it sends $f(z)$ to $-f(-z)dz$. So $s$-invariant $1$-forms in $V$ have a Taylor expansion of the form $\sum_{k \geq 0} a_k z^{2k+1} dz$ and hence vanish at $\wt{b}$. But not all forms in $V$ can vanish at $\wt{b}$ and $V^s$ is precisely the kernel of the evaluation map at $b$. Since $V^H$ is not in $V^s$ for any hyperplane reflection $s \notin H$, we have shown that $\omega$ only vanishes along the moveable fiber and at unramified points of $f: X \ra \bP^1$. In particular, the moving zeros on $W$ have odd order and the non-moving zeros have even order. Let $p$ and $q$ be the image of two such zeros on $\bP^1$. The argument in the final paragraph of Proposition \ref{P:MixedParity} shows that there is a rel deformation supported on the zeros in $f^{-1}(q)$. This rel deformation is not in the annihilator of the codimension one degeneration formed by moving $p$ into $q$. So this degeneration must be rank preserving. But this contradicts the results of Section \ref{S:NoRankThree}.
\end{proof}

\begin{proof}[Proof of Theorem \ref{T:HHLikePositiveFiberDimension}:]
By Corollary \ref{C:PositiveFiber} and Theorem \ref{T:PostiveFiber}, it suffices to classify the rank two contractive subvarieties with positive quadratic fiber dimension and where the inertia for the moveable fiber is $-I$. 

Let $m = \dim V$. Notice that $4 = 2r = -2m + m + (|\sigma|-1)$. So the number of hyperplane reflections is $m+4$. For each maximal parabolic subgroup $K$ of $G$, let $g_K$ be the genus of $X_K := Z/K$. Consider the map $f_K: Z/K \ra Z/G = \bP^1$ and let $D_K$ be the base locus for this map. By Riemann-Hurwitz, 
\[ |G/K| + \deg(D_K) = 2g_K - 2 = -2|G/K| + \frac{|G/K|}{2} + \sum_i \frac{|G/K| - F_K(\sigma_i)}{2}\]
where the sum ranges over the hyperplane reflections in inertia and where $F_K(\sigma_i)$ is the number of fixed points that $\sigma_i$ has on $G/K$. So 
\[ 2.5 + \frac{\deg(D_K)}{|G/K|} = \frac{m+4}{2} - \frac{1}{2} \sum_i \frac{F_K(\sigma_i)}{|G/K|}  \]
So
\[ \frac{1}{m+4} \sum_i \frac{F_K(\sigma_i)}{|G/K|} = 1 - \frac{5 + \frac{2\deg D_K}{|G/K|}}{m+4} \leq \frac{m-1}{m+4}. \]
In particular, this says that there are no maximal parabolic subgroups $K$ of $G$ so that the number of fixed points on $G/K$ for every hyperplane reflection exceeds $\frac{m-1}{m+4}$. Moreover, when $K = H$, the average fixed point ratio is exactly $\frac{m-1}{m+4}$ by Corollary \ref{C:QuadDIsZero}. (Note that the dihedral groups, $B_m$, and $F_4$ are the only Coxeter groups with more than one conjugacy class of hyperplane reflection.)

An explicit analysis of the sporadic groups shows that there are $(G,H)$ satisfying this equality only when $G = F_4$ and $H = B_3$, so the action of $G$ on $G/H$ is the action on the $24$-cell. The number of hyperplane reflection in monodromy is $8$ and an elementary computation verifies that it contains an equal number of the two different conjugacy classes of hyperplane reflections.  

For the classical series, $A_m, B_m, D_m$, there are actions on $G/K$ with $K$ maximal parabolic so that the smallest fraction of fixed points for a hyperplane reflection is $\frac{m-1}{m+1}, \frac{m-2}{m}, \frac{m-2}{m}$. This rules out $A_m, D_m$ and so we must only consider $B_m$. There is a $K$ so that one class of reflections has fixed point fraction $\frac{m-1}{m}$ and the other has $\frac{m-2}{m}$. Let there be $a$ of the first type and $b$ of the second type. So $a+b = m+4$ and we have $a \frac{m-1}{m} + (m+4-a) \frac{m-2}{m} \leq (m-1)$. In other words, $a + (m+4)(m-2) \leq (m-1)m$. So $a \leq 8-3m$, so $m = 2$, which places us in the dihedral case. 

For the dihedral groups $I(N)$ in their usual permutation action on the $N$-gon we see that the fixed point ratio is $\frac{1}{N}$ when $N$ is odd. Since the average ratio (over the generating set) is $\frac{1}{6}$, $N$ is even. When $N$ is even the ratio is either $0$ or $\frac{2}{N}$. Let $a$ and $b$ be the number of generators of each type and note that $a+b = 6$ and that $a > 0$. In order to have $\frac{1}{6}$ as the average for the generating set we need $2b = N$. So $(a,b,N) = (1,5,10), (2,4,8), (3,3,6)$. We ignore smaller values of $N$ since they correspond to rank two orbit closures in genus two or three, which are trivial. These dihedral loci are precisely the ones discovered by Eskin-McMullen-Mukamel-Wright \cite[Theorems 1.2 and 4.1]{EMMW}.
\end{proof}

\begin{rem}\label{R:F4Locus}
In the case that $G = F_4$ monodromy, the proof shows that then $V = \bR^4$, $G/H$ is the $24$-cell, and the monodromy contains $4$ short reflections, $4$ long reflections, and $-I$. We omit the proof that there is precisely one braid group orbit on $9$-tuples that generate $G$ of this type and whose product is the identity. Finally the proof gives that the fiber over the final branch point consists of $12$ double zeros. 
\end{rem}

\section{The primitive orbit closure in $\cQ(2^4)$}\label{S:B3}

The main result of this section is the following.

\begin{thm}\label{T:B3Construction}
There is a unique primitive orbit closure of rank at least two in $\cQ(2^4)$. It is rank $2$ rel $3$ and arithmetic.

Its boundary contains a rank $2$ rel $2$ primitive arithmetic orbit closure in $\cQ(4,2,2)$. Along with $\cQ(4,4)$ this is the only boundary divisor in the Mirzakhani-Wright partial compactification consisting of smooth genus three surfaces.

The primitive boundary divisor in $\cQ(4,2,2)$ itself contains a rank $2$ rel $1$ primitive arithmetic orbit closure in $\cQ(6,2)$ in its boundary. 
\end{thm}

Consider the five-dimensional locus $\bP\cQ(4,4) \subseteq \cM_3$. For each $(X,q_0) \in \cQ(4,4)$ there is a local system $L_X$ coming from the holonomy homomorphism. By Riemann-Roch, $h^0(K_X \otimes L_X) = 2$ and we can think of squares of sections of $K_X \otimes L_X$ as quadratic differentials with even order zeros that determine the same holonomy homomorphism as $q_0$. Write $q_0 = s_0^2$ and let $4p+4q$ be its divisor. Let $\omega$ be a holomorphic $1$-form on $X$ that has a divisor $p+q+Q$ where $Q$ is a sum of two points. 

Let $\cM$ be the locus in $\cQ(2^4)$ consisting of $(X, q_1)$ where $X \in \bP \cQ(4,4)$ and $q_1$ is a square of a section $s_1$ in $H^0(K_X \otimes L_X)$ that belongs to $\cQ(2^4)$. If it is nonempty, $\cM$ is $7$-dimensional. 

\begin{lem}\label{L:TangentQDs}
The holonomy cover $f: Y \ra X$ is given, at the level of function fields, by $w^2 = H$ where $H := \omega^2/q_0$. Moreover, $H^0(K_X \otimes L_X) = \{ (aH+b)s_0 : a, b \in \bC\}$. 
\end{lem}
\begin{proof}
 Note that $s_2 := \omega^2/s_0$ is an element of $H^0(K_X \otimes L)$. If $s_2 = cs_0$ for $c \in \bC$, then $s_0^2 = q_0$ is a square of a multiple of $\omega$, contradicting primitivity. This establishes the second claim. If $\alpha^2 := f^* q_0$, then set $w = f^*\omega/\alpha$ to see that $w^2 = H \circ f$.
\end{proof}

\begin{cor}\label{C:CodimOne}
$\cM$ is nonempty and codimension one in $\cQ(2^4)$.
\end{cor}
\begin{proof}
For generic choices of $a,b$, $aH+b$ is not branched over $0$. So the divisor of $(aH+b)s_0$ is $\sum_{i=1}^4 p_i$ where $p_i \ne p_j$ if $i \ne j$. So its square is in $\cQ(2^4)$.
\end{proof}

Write $\eta := f^* q_1$. Let $\wt{\cM}$ be the locus of holonomy double covers of quadratic differentials in $\cM$. 

\begin{prop}\label{P:B3IsAIS}
$\wt{\cM}$ is defined by a torsion condition on the zeros of $\eta$.
\end{prop}
Thus, $\wt{\cM}$ is an invariant subvariety, see \cite[Definition 2.16]{Wsurvey}.
\begin{proof}
By Lemma \ref{L:TangentQDs}, $\eta$ has simple zeros at points in $(f \circ H)^{-1}(c)$ for some $c \in \bC$. If $c \ne 0$, then choose $\lambda$ so that $\lambda^2 = c$. The zeros of $\eta$ therefore satisfy the torsion relation $\sum_{z: w(z) = \lambda} z - \sum_{z: w(z) = -\lambda}z = 0$, which is the divisor of $\frac{w-\lambda}{w+\lambda}$. The relation holds even at $c = 0$ since torsion conditions are closed conditions. Labeling the points in $\{z \in Y: w(z) = \lambda\}$ as $\{z_1, \hdots, z_4\}$ and letting $J: Y \ra Y$ be the holonomy involution, the torsion condition becomes $\sum_i (z_i - J(z_i)) = 0$. The torsion conditions that hold generically on the factor of the Jacobian determined by $T_{(Y, \eta)} \wt{\cM}$ are $J$-invariant combinations of the divisors of $\eta$. Specifically, they are spanned by $z_j - z_1 = J(z_1) - J(z_j)$ for $j \ne 1$. In particular, the conditions are all $J$-invariant whereas the new one we found is $J$-anti-invariant. This new torsion condition defines $\cM$ since it is codimension one by Corollary \ref{C:CodimOne}. 
\end{proof}

\begin{thm}\label{T:B3IsPrimitive}
$\cM$ is a primitive orbit closure in $\cQ(2^4)$.
\end{thm}
\begin{proof}
If $\cM$ is not primitive, then it is a locus of degree $d$ covers of a locus in a lower genus stratum $\cQ'$. The zeros in $\cQ'$ are either unbranched double zeros or marked points whose preimages are either unramified or simply ramified. Since $\cQ'$ must have some zeros, it has at least one and at most two double zeros. Since $\cM$ has rel three, $\cQ'$ has rel at least three and so it must have a marked point. It follows that the zeros on $\cQ'$ have order $(2,0,0)$ and $d=2$. Since the typical curve in $\cQ(4,4)$ is not hyperelliptic, $\cQ' = \cQ(2,0,0,-1,-1)$. But this has rank one, a contradiction. 
\end{proof}

\begin{rem}\label{R:EMMW}
The rank $2$ rel $2$ locus in $\cQ(2^3, -1^2)$ discovered by Eskin-McMullen-Mukamel-Wright \cite{EMMW} can be constructed analogously starting with the four-dimensional locus $\bP \cQ(4,1,-1)$ in $\cM_{1,2}$.
\end{rem}

We have seen in Theorem \ref{T:PostiveFiber} that $\cM$ is the unique primitive orbit closure in $\cQ(2^4)$ and so it is a Hurwitz-Hecke construction with monodromy in $B_3$ and inertia a collection of generators consisting of $2$ short and $8$ long reflections. To summarize, 

\begin{cor}\label{C:RamificationProfiles}
For a generic element $(X, q_0) \in \cQ(4,4)$, $\bP H^0(K_X \otimes L_X)$ has the following properties:
\begin{enumerate}
    \item There are exactly $2$ elements of $\cQ(4,4)$.
    \item There are exactly $8$ elements of $\cQ(4,2,2)$
    \item All remaining elements are in $\cQ(2,2,2,2)$.
\end{enumerate}
\end{cor}

\begin{proof}[Proof of first two claims in Theorem \ref{T:B3Construction}:] The first claim is a combination of Proposition \ref{P:B3IsAIS} and Theorem \ref{T:B3IsPrimitive}. So we concentrate on the second claim. Let $\cN$ be a codimension one nontrivial boundary orbit closure in the Mirzakhani-Wright compactification of $\cM$. Since $\cN$ is nontrivial and arithmetic, it must be rank two rel two. Let $\pi: \overline{\cM} \ra \overline{\cM_3}$ be the projection. The image is $\bP(\cQ(4,4))$ and the fiber over a point in the image is $\bP^1$. The fiber can be thought of as describing the location of the moveable point on $Y = \bP^1$. By Corollary \ref{C:RamificationProfiles}, moving the moveable fiber to these points produces a codimension one boundary of $\cM$ that either coincides with $\cQ(4,4)$ or is codimension one in $\cQ(4,2,2)$. These are the only two possibilities for $\cN$ if it contains smooth genus three surfaces. Call the latter boundary $\cM'$. The primitivity of $\cM'$ follow as in the proof of Corollary \ref{C:PositiveFiber}.
\end{proof}

Let $\cM''$ be the intersection of $\cQ^{nonhyp}(6,2)$ and the closure of $\cM$ in the Mirzakhani-Wright partial compactification. 

\begin{lem}
If $\cM''$ is nonempty then it is a codimension one rank two primitive invariant subvariety of $\cQ^{nonhyp}(6,2)$. 
\end{lem}
\begin{proof}
If $\cM''$ is nonempty, then it is codimension at most two in $\overline{\cM}$. It follows that it is codimension in $\overline{\cM}$ is exactly two since $\cQ(6,2)$ is codimension two in $\overline{\cQ(2^4)}$. Since the rel of $\cQ(6,2)$ is two, it follows that $\cM''$ cannot be rank one since then its codimension in $\overline{\cM}$ would be at least three. This shows that $\cM''$ is a rank two rel one invariant subvariety of $\cQ(6,2)$. If it weren't primitive, it would consist of degree $d$ covers of a locus in a stratum $\cQ'$ of quadratic differentials of rank two and rel one. So there is one even order zero and it must have order $2$ and so its ramification profile must be $(1,2)$. But then there must be poles which is a contradiction because under a degree three map each pole has a pole or simple zero in its preimage.
\end{proof}

The proof of Theorem \ref{T:B3Construction} is completed with the following.

\begin{prop}
$\cM''$ is nonempty
\end{prop}
\begin{proof}
It suffices to produce one element $(X, q) \in \cQ(4,4)$ that has a second quadratic differential $(X, q') \in \cQ(6,2)$. We start with a meromorphic quadratic differential $\alpha \in \cQ(-3,-1)$ and mermorphic abelian differential $\theta \in \cH(-1,-1)$ whose divisors are $-3a-b$ and $-c-d$. We suppose that the four points in the divisor are distinct. Then $t := \frac{\theta^2}{\alpha} = \frac{(z-a)^3(z-b)}{(z-c)^2(z-d)^2}$ in a coordinate $z$ on $\bP^1$. We choose $\alpha$ and $\beta$ so that $\pm i$ are not branch points of $t(z)$. This means that $w^2 = (t-i)(t+i) = t^2+1$ determines a hyperelliptic genus three curve $X$. Let $\pi: X \ra \bP^1$ be its projection to the $t$ coordinate, i.e. the quotient by the hyperelliptic involution. Define $H: X \ra \bP^1$ given by $w + t$. Note that $\frac{1}{H} = w-t$. Thinking of $t: X \ra \bP^1$, we have $t = \frac{H - \frac{1}{H}}{2} = \frac{H^2-1}{2H}$ and so $H$ has degree $4$ since $t$ has degree $8$. Set $\omega := \frac{\pi^* \theta}{w}$. This form has divisor
\[ \pi^*(c+d) = \frac{1}{2}\left(H^*(0) + H^*(\infty)\right) \]
Note that
\[ \pi^*(3a+b) = H^*(1) + H^*(-1). \]
Write $H^*(0) = 2A$, $H^*(\infty) = 2B$, and $H^*(1) = 3P+R$ for some points $P,R \in X$ and degree two effective divisors $A$ and $B$ on $X$. Set
\[ q := \frac{\omega^2}{H} \qquad \text{and} \qquad q' := (H-1)^2 q. \]
Then $(q) = 4B$ and $(q') = 6P+2R$. Moreover, $H$ is not a square since otherwise it would be the square of a degree two map, contradicting the fact that it has local degree three at $P$. Hence $q$ and $q'$ are quadratic differentials with the same nontrivial holonomy. Since $(X,(H-s)^2q) \in \cM$ for generic $s$, letting $s$ tend to $1$ shows that $(X,q') \in \cM''$ as desired.
\end{proof}

\section{The new orbit closure in $\cQ(1^{12}, -1^4)$}

The main result of this section is the following. 

\begin{thm}\label{T:F4Locus}
There is a rank 2 rel 0 arithmetic orbit closure in $\cQ(1^{12}, -1^4)$ whose holonomy covers are given by a Hurwitz-Hecke construction whose monodromy is described by Remark \ref{R:F4Locus}. 
\end{thm}

\begin{proof}[Proof of Theorem \ref{T:New}:] This is Theorem \ref{T:B3Construction} and \ref{T:F4Locus}.     
\end{proof}

We will begin by reviewing the definition of the $F_4$ Coxeter group and its action on the $24$-cell in $\bH$. 

Let $\bH_\bZ$ be the integer quaternions. The \emph{Hurwitz quaternions} are the subring $\bH_\bZ \cup (\bH_\bZ + \frac{1+i+j+k}{2})$ of quaternions $\bH$. Setting $\zeta_8 = \frac{1+i}{\sqrt{2}} = e^{2\pi i/8}$, the Hurwitz quaternions can also be written as $\bH_\bZ \cup \left( \bH_\bZ + \frac{\zeta_8 + \zeta_8 j}{\sqrt{2}} \right)$. Let $T$ be the unit norm Hurwitz quaternions. Their convex hull in $\bR^4$, which we identify with $\bH$, is the \emph{$24$-cell}. There are $8$ unit norm integer quaternions, i.e. $\{\pm 1, \pm i, \pm j, \pm k\}$ and $16$ more in the Hurwitz quaternions, i.e. $\frac{\pm 1 \pm i \pm j \pm k}{2} = \frac{\pm \zeta_8^{\pm 1} \pm \zeta_8^{\pm 1}j}{\sqrt{2}}$. Now $\bH$ is an $\bH \times \bH$-bimodule where $(a,b)$ sends $x \in \bH$ to $axb^{-1}$. The pairs that acts trivially are $(a,a)$ where $a \in \bR$. Write $\bH \times_{\bR} \bH$ for the quotient. So $T \times_{\pm 1} T$ is a group of order $288$ that permutes $T$. The same is true of $(\zeta_8 T) \times_{\pm 1} (\zeta_8 T)$. This generates a subgroup of $\mathrm{SO}(4)$ of order $576$ that permutes $T$. The final element we need to generate $F_4$ is the $\bZ/2$ action of quaternionic conjugation. 

\begin{lem}
The group of order $1152$ we have described is the full stabilizer of $T$ in $\mathrm{O}(4)$. 
\end{lem}
\begin{proof}
Let $F$ be our group and $G$ the stabilizer of $T$ in $\mathrm{O}(4)$. Since $F \leq G$, we must show that $|F| = |G|$. Note that $F$ and hence $G$ acts transitively on the $24$ elements of $T$. The vertex stabilizer, say the stabilizer of $1$, in $G$ must permute the $6$ vertices of $T$ perpendicular to $1$, i.e. $\{\pm i, \pm j, \pm k\}$. The subgroup of $\mathrm{O}(3)$ that permutes these vectors is the octahedral symmetry group, which has order $48$. So $|G| \leq 24\cdot 48 = 1152 = |F|$.
\end{proof}

\begin{lem}\label{L:TuptoZ2}
$T$ is a $\bZ/2$ central extension of $A_4$.
\end{lem}
\begin{proof}
Consider the action of $T$ on $\bH$ by $axa^{-1}$. This action has kernel $\{\pm 1\}$. Moreover, it preserves the real line and hence its perpendicular, which is $\bR i + \bR j + \bR k$. This map is norm-preserving so it preserves the set of Hurwitz quaternions of norm $3$ in $\bR^\perp$. These are the vertices of the tetrahedron $V$ and its conjugate $V'$, i.e. $\pm i \pm j \pm k$. The vertices of $V$ may be taken to be those with an even number of negative coefficients. This set is preserved by the $T$-action, so $T$ acts by orientation preserving isometries of the tetrahedron, i.e. by $A_4$.
\end{proof}

\begin{lem}
The subgroup $K$ of $F_4$ that is $\bC$-linear, i.e. transformation that commute with left multiplication by $i$, consists of transformation of the form $x \ra axb$ where $a \in \bC$ and $|K| = 96$.
\end{lem}
\begin{proof}
Applying the condition to $1$ we have that $iab = aib$, i.e. $i$ and $a$ commute, i.e. $a \in \bC$. If $a \in T \bigcup \zeta_8 T$, then $a \in \{\pm 1, \pm i, \pm \zeta_8, \pm i \zeta_8\} = \langle \zeta_8 \rangle$. Each comes with $24$ choices for $b$ and then we have to account for the quotient by $\pm 1$. So we get a group of size $96$.
\end{proof}

\begin{lem}
The image of $K$ in $\mathrm{PSL}(2, \bC)$ is $A_4$; so $K$ is a  $\bZ/8$ central extension of $A_4$. Moreover, the image of $K$ under the determinant map to $\bC$ is $\langle \zeta_4 \rangle$, so $K = T \rtimes \bZ/4$. In particular, $T$ is the preimage of $A_4$ under $\langle \pm I \rangle \ra \mathrm{SL}(2, \bC) \ra \mathrm{PSL}(2, \bC)$. Perhaps most usefully, $K = T \times_{\pm 1} \bZ/8$, which is the quotient by the $\bZ/2$ subgroup $(a,b)$ where $a = -\mathrm{id}$ and $b$ is the unique element of order $2$.
\end{lem}
\begin{proof}
For the first claim, note that elements of $K$ of the form $ax$ are sent to matrices $\mathrm{diag}(a,a)$ where $a \in \langle \zeta_8 \rangle$. So these are in the kernel of the map to $\mathrm{PSL}(2, \bC)$. Moreover, it is clear that if, for some $b \in T$ there is $\lambda \in \bC$ so that $xb = \lambda x$ for all $x \in \bH$ then $b = \lambda \in \bC$ (by setting $x = 1$) and so $b = \lambda \in \bR$ (by setting $x = j$) and so $b = \pm 1$. So $T/\{\pm 1\}$ is the image of $K$ in $\mathrm{PSL}(2, \bC)$. But this is $A_4$ by Lemma \ref{L:TuptoZ2}.

To see the second claim, consider the map $K \ra \langle \zeta_8 \rangle / \langle \pm 1 \rangle$ given by sending $axb$ to $a$. The kernel consists of maps of the form $xb$ where $b \in T$. A section sends the generator of $\bZ/4$ to the map $x \ra \zeta_8 x \zeta_8^{-1}$. Notice that if $b = e + if + jg + hk$, then as a complex matrix $b$ is $\begin{pmatrix} e+if & -g+ih \\ g+hi & e-if \end{pmatrix} $. The determinant is $1$ since $b$ has norm $1$.
\end{proof}

In the quaternions, the inner product is given by $2\langle u, v \rangle = u \overline{v} + v \overline{u}$. So given a unit vector $v$, the corresponding hyperplane reflection $r_v: \bH \ra \bH$ is given by 
\[ r_v(u) = u - 2\langle u, v \rangle v = u - (u + v \overline{u} v) = -v\overline{u}v. \]
In particular, up to conjugacy there are two hyperplane reflections in $F_4$, i.e. $r_v$ where either $v \in T$ or $v \in \zeta_8 T$. When $v \in T$, e.g. when $v = 1$, there are six vectors in $T$ perpendicular to $v$ and hence fixed by $r_v$, e.g. those in $\{\pm i, \pm j, \pm k\}$. When $v \in \zeta_8 T$, e.g. when $v = \zeta_8$, there are $12$ perpendicular vectors in $T$, e.g. $\pm j, \pm k, \pm \frac{1-i\pm j \pm k}{2}$. Finally,
\[ r_a \circ r_b(x) = (a \overline{b})x(\overline{a}b)  \]

Let $z := -\mathrm{id}_\bH$ be the central involution in $F_4$. Choose the following four ordered pairs of unit normals. 

\begingroup
\[
\begin{array}{c|c||c|c}
a\in T
&
b\in \zeta_8 T
&
a\overline b
&
\overline a b
\\ \hline
k
&
\zeta_8(-k)
&
\zeta_8^3
&
\zeta_8^3
\\[4pt]
\dfrac{1-i-j+k}{2}
&
\zeta_8\dfrac{1-i-j+k}{2}
&
\zeta_8^{-1}
&
\zeta_8\dfrac{1-i-j-k}{2}
\\[8pt]
\dfrac{1-i-j-k}{2}
&
\zeta_8\dfrac{1-i-j-k}{2}
&
\zeta_8^{-1}
&
\zeta_8\dfrac{1-i+j-k}{2}
\\[8pt]
\dfrac{1-i+j-k}{2}
&
\zeta_8\dfrac{1-i+j-k}{2}
&
\zeta_8^{-1}
&
\zeta_8\dfrac{1-i+j+k}{2}
\end{array}
\]
\endgroup

Number the rows by $\nu=1,2,3,4$, and set
\[
t_{2\nu-1}=r_{a_\nu},
\qquad
t_{2\nu}=r_{b_\nu},
\qquad
g_\nu=t_{2\nu-1}t_{2\nu}.
\]
All products of transformations act right-to-left. We record the following group theoretic computation, whose details we omit.

\begin{lem}\label{lem:tuple}
The tuples
\[
\sigma=(t_1,\ldots,t_8,z),
\qquad
\sigma_0=(g_1,g_2,g_3,g_4,z)
\]
have product one and generate $F_4$ and $K$, respectively.
The $5$-tuple merge determines a connected Riemann surface of the same genus as the $8$-tuple.
\end{lem}

\begin{proof}[Proof of Theorem \ref{T:F4Locus}:]
Let $G:= F_4$ which acts irreducibly on $V := \bR^4$ and on the $24$-cell with point stabilizer $H$. Given a point $f: X \ra \bP^1$ in the Hurwitz space $\cL$ determined by $\sigma$, let $Z \ra \bP^1$ be its Galois closure. A computation using the equivariant Riemann-Hurwitz theorem (see \cite[Section 2]{Apisa2023}) shows that $\dim H^{1,0}(Z)[V]^H = 2$. Let $\Sigma_Z$ be the preimage of the branch point with inertia $z$ and let
\[ \wt{\cM} := \{(f: X \ra \bP^1, \omega) : f \in \cL, \omega \in H^{1,0}(Z)[V]^H, \mathrm{div}(\omega) = \sum_{z \in \Sigma_Z} z \}. \]
If it is nonempty, then by \cite{Apisa2023}, $\wt{\cM}$ has codimension $\dim V$. Let $\cM$ be the image of $\wt{\cM}$ in $\cH(2^{12})$. By the argument in Eskin-McMullen-Mukamel-Wright \cite[Proposition 4.19]{EMMW}, $\dim \cM = \dim \wt{\cM}$. By Apisa \cite{Apisa2023}, $\cM$ is a rank $2$ rel $0$ arithmetic invariant subvariety if it is nonempty. 

Consider the partial compactification $\overline{\cL}$ in the admissible cover compactification consisting of points $f: X \ra \bP^1$ with smooth domains and Galois closure $Z \ra \bP^1$. These covers factors through a double cover of a genus three surface $Y$ which admits a map $h: Y \ra \bP^1$, with Galois closure $W \ra \bP^1$. Therefore, it suffices to produce a Riemann surface $Y$ with a degree $12$ map $h: Y \ra \bP^1$ with monodromy in $K/\{\pm 1\}$ given by $\sigma_0$ in Lemma \ref{lem:tuple} and so all zeros are simple and appear on a single fiber of $h$. 

Recall that the modular curve $X(N)$ is the compactification $\bH/\Gamma(N)$, which is the collection of tuples $(E, p_1, p_2)$ where $E = \bC/ \Lambda$ where $\Lambda = \bZ \cdot \omega_1 \oplus \bZ \cdot \omega_2$ and $p_i = \frac{\omega_i}{N}$. In particular, if $N = cd$, then there is a natural map $X(N) \ra X(d)$ given by sending $(E,p, q)$ to $(E, cp, cq)$. Similarly, $X_0(N)$ is the compactification of $\bH/\Gamma_0(N)$ the collection of tuples $(E, C)$ where $C$ is a cyclic subgroup of $E[N]$ of order $N$. 

Figure~\ref{fig:modular_covers} summarizes the maps between modular curves that we will use.

\begin{figure}[htbp]
\centering
\begin{tikzcd}[row sep=large, column sep=large]
  Z \arrow[d,"4"] \arrow[r, "2"]
  & X(12)
    \arrow[d,"4"]
  & {}
  \\
  X
    \arrow[r,"2"']
  & Y:=X\bigl(\Gamma(3)\cap\Gamma_1(4)\bigr)
    \arrow[r,"12"] \arrow[d,"6"']
  & X(3) = \bP^1 = Z/K
    \arrow[d,"3"]
  \\
  {}
  & X_0(12) = \bP^1 = X/C_{12}
    \arrow[r,"6"']
  & X_0(3) = \bP^1 
\end{tikzcd}
\caption{The covers of $X_0(3)$ in the $F_4$ construction. The labels give the degrees of the maps.}
\label{fig:modular_covers}
\end{figure}
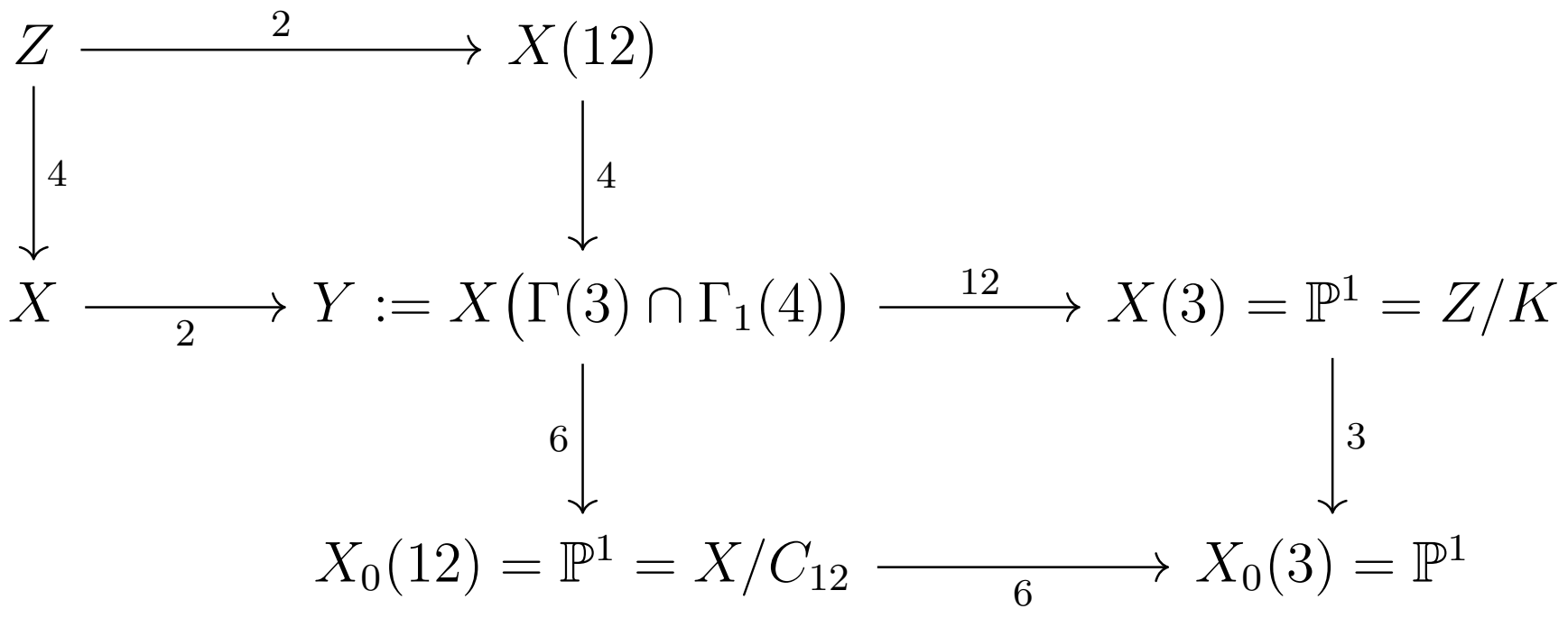

\begin{lem}
The map $X(12) \ra X_0(3)$ is the Galois closure of the map $X_0(12) \ra X_0(3)$. The monodromy is given by $\sigma_0$ in Lemma \ref{lem:tuple}.
\end{lem}
\begin{proof}
The map $X(12) \ra X(3)$ is a degree $48$ cover of $X(3) = \bP^1$ branched over the four cusps and with monodromy group
\[ \Gamma(3)/\Gamma(12) = \mathrm{SL}(2, \bZ/4) \cong K/\{ \pm \mathrm{id} \}. \]
Identifying $K$ with its image in $\mathrm{U}(2, \bC)$, the isomorphism
\[ \phi: K/\{\pm \mathrm{id} \} \ra \mathrm{SL}(2, \bZ/4) \]
is the one that sends $\frac{1-i}{2} \begin{pmatrix} 1 & 1 \\ 1 & -1 \end{pmatrix}$ to $\begin{pmatrix} 0 & 1 \\ -1 & 0 \end{pmatrix}$ and $\begin{pmatrix} 1 & 0 \\ 0 & i \end{pmatrix}$ to $\begin{pmatrix} 1 & 1 \\ 0 & 1 \end{pmatrix}$. The four cusps of $X(3)$ are represented by $\infty,-1,0,1$. Positively oriented generators of their stabilizers in $\Gamma(3)$ are
\[
\begin{aligned}
P_{\infty}&=\begin{pmatrix}1&3\\0&1\end{pmatrix}, & P_{-1}&=\begin{pmatrix}4&3\\-3&-2\end{pmatrix},\\[3pt]
P_0&=\begin{pmatrix}1&0\\-3&1\end{pmatrix}, & P_1&=\begin{pmatrix}-2&3\\-3&4\end{pmatrix}.
\end{aligned}
\]
Each matrix fixes the indicated cusp, has determinant $1$, and is
congruent to the identity modulo $3$. They satisfy
\[
P_{\infty}P_{-1}P_0P_1=I.
\]
Under $\phi$ these are the elements of $\sigma_0$ in Lemma \ref{lem:tuple}. 
\end{proof}

If $\tau$ is a coordinate on the upper half-plane then it is standard in theory of modular forms to set $q := e^{2\pi i \tau}$ and $D=dq/q$. For $m>0$, let
\[
\eta(\tau)=q^{1/24}\prod_{n\geq1}(1-q^n),
\qquad
A(\tau)=\sum_{m,n\in\mathbb Z}q^{m^2+mn+n^2} \qquad \eta_m=\eta(m\tau)^4D.
\]
We will use the following facts about modular forms. 

\begin{lem}
For $m=1,2,4$, $\eta_m$ is a twisted meromorphic one-form on $X_0(4)$ with character that sends $\gamma=\begin{pmatrix}a&b\\c&d\end{pmatrix}$ to, respectively,
\[
(-1)^b\zeta_3^{2ab},\qquad
\zeta_3^{ab},\qquad
(-1)^{c/4}\zeta_3^{2ab}.
\]
The quotient $f(\tau)=A(\tau)/\eta(2\tau)^2$ of two weight-one
forms transforms by
\[
f(\gamma\tau)
=(-1)^{b+c/4+(d-1)/2}(-1)^{(d-1) \text{ mod 3}}\zeta_3^{-ab}f(\tau).
\]
Consequently the twisted quadratic differential $\omega = f \eta_1 \eta_4$ has character,
\[(-1)^{(d-1)/2} (-1)^{(d-1) \text{ mod 3}}\zeta_3^{-ab}.\]
This character is trivial on $\Gamma(3)\cap\Gamma_1(4)$, so $\omega$ pulls back to an untwisted meromorphic quadratic differential on $X(\Gamma(3)\cap\Gamma_1(4))$.
\end{lem}

\begin{lem}
The (genus zero) modular curve $X_0(3)$ has two cusps and a unique elliptic point $b$. The form $A(\tau)^2 d\tau$ has simple poles at the cusps and no other zeros or poles. Pullbacks of the form to $\bH/\Gamma$ where $\Gamma$ is a torsionfree subgroup of $X_0(3)$ have double zeros at preimages of $b$. 

On $Y$, $\omega \in \cQ(1^{12}, -1^4)$ and the zeros are a fiber of the map to $X(3)$.
\end{lem}
\begin{proof}
The number of cusps of $X_0(3)$ and the invariance of $A(\tau)^2 d\tau$ under $\Gamma_0(3)$ is classical. Indeed $A(\tau)^2 d\tau$ is a weight $2$ modular form, meaning that it has at most simple poles at the cusps and is holomorphic on the rest of $X_0(3)$. Since the sum of orders of zeros and poles is $-2$, there must be simple poles at both cusps. 

The elliptic point $b$ of $X_0(3)$ is degree three and so there is an element $g \in \Gamma_0(3)$ that acts on a neighborhood of $b$ by $\tau \ra \zeta_3 \tau$. Writing $A(\tau)^2 d\tau = \sum_k a_k \tau^k d\tau$ we have that $\sum_{k \geq 0} a_k \tau^k d\tau = \sum_{k \geq 0} \zeta_3^{k+1} a_k \tau^k d\tau$, which shows that $a_k = 0$ unless $k \equiv 2$ mod $3$. (The complex coordinate $w$ on $X_0(3)$ in a neighborhood of $b$ satisfies $w^3 = \tau$, which is why $A^2 d\tau$ does not vanish at $b$ on $X_0(3)$.)

Since the Dedekind $\eta$-function is nonvanishing on $\bH$, the zeros of $\omega$ are half the zero divisor of $A(\tau)^2 d\tau$, i.e. there are two simple zeros, one at each of the two preimages of the elliptic point $b$ under $X_0(12) \ra X_0(3)$. On $Y$ this is a full preimage of the map to $X(3)$. Therefore, on $Y$, $\omega \in \cQ(1^{12}, -1^4)$. 
\end{proof}

\end{proof}

\section{Billiards and surfaces on the orbit closure in $\cQ(1^{12}, -1^4)$}

The main result of this section is the following.

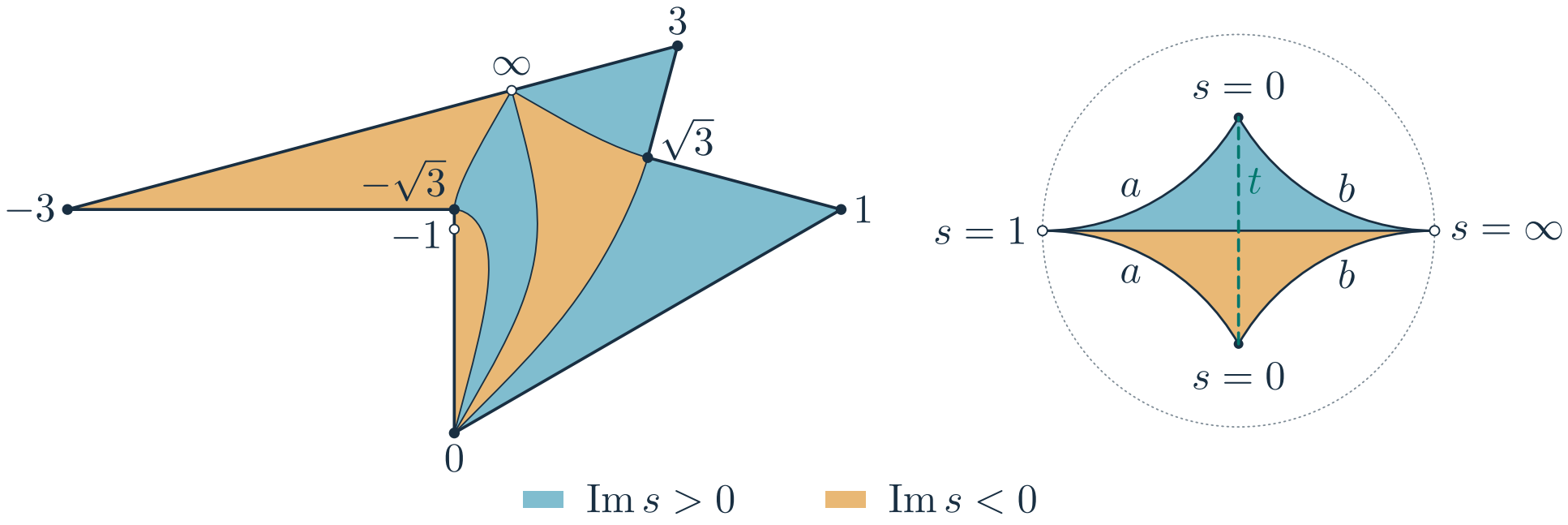
\begin{figure}[htbp]
\centering
\resizebox{.99\linewidth}{!}{%
\begin{tikzpicture}[font=\small,text=ink,line join=round,line cap=round]
\begin{scope}[x=3.65cm,y=3.65cm]
\coordinate (a) at (0.000000,0.000000);
\coordinate (b) at (1.000000,0.000000);
\coordinate (d) at (1.000000,-0.577350);
\coordinate (e) at (2.000000,0.000000);
\coordinate (f) at (1.500000,0.133975);
\coordinate (g) at (1.577350,0.422650);
\coordinate (c) at (1.000000,-0.050938);
\coordinate (h) at (1.148222,0.307665);
\def\edgedf{%
  .. controls (1.117794,-0.458625) and (1.240602,-0.342704) .. (1.334932,-0.203577)
  .. controls (1.346256,-0.186993) and (1.357203,-0.170151) .. (1.367763,-0.153071)
  .. controls (1.380748,-0.132067) and (1.393149,-0.110702) .. (1.404962,-0.089017)
  .. controls (1.419466,-0.062388) and (1.433091,-0.035280) .. (1.445790,-0.007744)
  .. controls (1.466777,0.038284) and (1.486097,0.085275) .. (1.500000,0.133975)
}
\def\edgefd{%
  .. controls (1.486097,0.085275) and (1.466777,0.038284) .. (1.445790,-0.007744)
  .. controls (1.433091,-0.035280) and (1.419466,-0.062388) .. (1.404962,-0.089017)
  .. controls (1.393149,-0.110702) and (1.380748,-0.132067) .. (1.367763,-0.153071)
  .. controls (1.357203,-0.170151) and (1.346256,-0.186993) .. (1.334932,-0.203577)
  .. controls (1.240602,-0.342704) and (1.117794,-0.458625) .. (1.000000,-0.577350)
}
\def\edgedb{%
  .. controls (1.025225,-0.481747) and (1.052465,-0.386571) .. (1.072440,-0.289682)
  .. controls (1.074856,-0.277675) and (1.077117,-0.265636) .. (1.079162,-0.253560)
  .. controls (1.081512,-0.239684) and (1.083578,-0.225758) .. (1.085228,-0.211780)
  .. controls (1.086965,-0.197050) and (1.088242,-0.182261) .. (1.088817,-0.167438)
  .. controls (1.089424,-0.151602) and (1.089238,-0.135716) .. (1.087762,-0.119930)
  .. controls (1.086185,-0.103204) and (1.083164,-0.086541) .. (1.077736,-0.070613)
  .. controls (1.072010,-0.053824) and (1.063449,-0.037741) .. (1.051109,-0.024865)
  .. controls (1.037797,-0.010943) and (1.019535,-0.000726) .. (1.000000,0.000000)
}
\def\edgebd{%
  .. controls (1.019535,-0.000726) and (1.037797,-0.010943) .. (1.051109,-0.024865)
  .. controls (1.063449,-0.037741) and (1.072010,-0.053824) .. (1.077736,-0.070613)
  .. controls (1.083164,-0.086541) and (1.086185,-0.103204) .. (1.087762,-0.119930)
  .. controls (1.089238,-0.135716) and (1.089424,-0.151602) .. (1.088817,-0.167438)
  .. controls (1.088242,-0.182261) and (1.086965,-0.197050) .. (1.085228,-0.211780)
  .. controls (1.083578,-0.225758) and (1.081512,-0.239684) .. (1.079162,-0.253560)
  .. controls (1.077117,-0.265636) and (1.074856,-0.277675) .. (1.072440,-0.289682)
  .. controls (1.052465,-0.386571) and (1.025225,-0.481747) .. (1.000000,-0.577350)
}
\def\edgefh{%
  .. controls (1.491513,0.136292) and (1.483120,0.138941) .. (1.474775,0.141721)
  .. controls (1.373987,0.175939) and (1.282146,0.230932) .. (1.190151,0.283465)
  .. controls (1.176171,0.291526) and (1.162197,0.299597) .. (1.148222,0.307665)
}
\def\edgehf{%
  .. controls (1.162197,0.299597) and (1.176171,0.291526) .. (1.190151,0.283465)
  .. controls (1.282146,0.230932) and (1.373987,0.175939) .. (1.474775,0.141721)
  .. controls (1.483120,0.138941) and (1.491513,0.136292) .. (1.500000,0.133975)
}
\def\edgebh{%
  .. controls (1.000251,0.008653) and (1.002152,0.017167) .. (1.004259,0.025529)
  .. controls (1.006686,0.034822) and (1.009719,0.043946) .. (1.013057,0.052947)
  .. controls (1.016477,0.062149) and (1.020234,0.071222) .. (1.024194,0.080203)
  .. controls (1.027905,0.088613) and (1.031798,0.096943) .. (1.035813,0.105213)
  .. controls (1.069970,0.174480) and (1.109938,0.240649) .. (1.148222,0.307665)
}
\def\edgehb{%
  .. controls (1.109938,0.240649) and (1.069970,0.174480) .. (1.035813,0.105213)
  .. controls (1.031798,0.096943) and (1.027905,0.088613) .. (1.024194,0.080203)
  .. controls (1.020234,0.071222) and (1.016477,0.062149) .. (1.013057,0.052947)
  .. controls (1.009719,0.043946) and (1.006686,0.034822) .. (1.004259,0.025529)
  .. controls (1.002152,0.017167) and (1.000251,0.008653) .. (1.000000,0.000000)
}
\def\edgedh{%
  .. controls (1.053847,-0.482915) and (1.110805,-0.389899) .. (1.155482,-0.290613)
  .. controls (1.161914,-0.276094) and (1.168013,-0.261426) .. (1.173675,-0.246589)
  .. controls (1.180529,-0.228625) and (1.186741,-0.210411) .. (1.192118,-0.191950)
  .. controls (1.198259,-0.170881) and (1.203306,-0.149487) .. (1.207037,-0.127859)
  .. controls (1.211265,-0.103403) and (1.213793,-0.078652) .. (1.214571,-0.053845)
  .. controls (1.215321,-0.030313) and (1.214501,-0.006742) .. (1.212381,0.016703)
  .. controls (1.210082,0.042212) and (1.206259,0.067567) .. (1.201490,0.092726)
  .. controls (1.195585,0.123848) and (1.188275,0.154683) .. (1.180520,0.185390)
  .. controls (1.170155,0.226253) and (1.159104,0.266937) .. (1.148222,0.307665)
}
\def\edgehd{%
  .. controls (1.159104,0.266937) and (1.170155,0.226253) .. (1.180520,0.185390)
  .. controls (1.188275,0.154683) and (1.195585,0.123848) .. (1.201490,0.092726)
  .. controls (1.206259,0.067567) and (1.210082,0.042212) .. (1.212381,0.016703)
  .. controls (1.214501,-0.006742) and (1.215321,-0.030313) .. (1.214571,-0.053845)
  .. controls (1.213793,-0.078652) and (1.211265,-0.103403) .. (1.207037,-0.127859)
  .. controls (1.203306,-0.149487) and (1.198259,-0.170881) .. (1.192118,-0.191950)
  .. controls (1.186741,-0.210411) and (1.180529,-0.228625) .. (1.173675,-0.246589)
  .. controls (1.168013,-0.261426) and (1.161914,-0.276094) .. (1.155482,-0.290613)
  .. controls (1.110805,-0.389899) and (1.053847,-0.482915) .. (1.000000,-0.577350)
}
\fill[sand] (a) -- (b) \edgebh -- (a) -- cycle;
\fill[sand] (b) -- (c) -- (d) \edgedb -- cycle;
\fill[sea] (b) \edgebd \edgedh \edgehb -- cycle;
\fill[sand] (d) \edgedf \edgefh \edgehd -- cycle;
\fill[sea] (d) -- (e) -- (f) \edgefd -- cycle;
\fill[sea] (f) -- (g) -- (h) \edgehf -- cycle;
\draw[ink,thin] (d) \edgedf;
\draw[ink,thin] (d) \edgedb;
\draw[ink,thin] (f) \edgefh;
\draw[ink,thin] (b) \edgebh;
\draw[ink,thin] (d) \edgedh;
\draw[ink,thick] (a)--(b)--(d)--(e)--(f)--(g)--cycle;
\filldraw[draw=ink,fill=ink] (a) circle[radius=1.25pt] node[left,inner sep=3pt] {$-3$};
\filldraw[draw=ink,fill=ink] (b) circle[radius=1.25pt] node[above left,inner sep=2pt] {$-\sqrt3$};
\filldraw[draw=ink,fill=white] (c) circle[radius=1.25pt] node[left,inner sep=3pt,yshift=-2pt] {$-1$};
\filldraw[draw=ink,fill=ink] (d) circle[radius=1.25pt] node[below,inner sep=3pt] {$0$};
\filldraw[draw=ink,fill=ink] (e) circle[radius=1.25pt] node[right,inner sep=3pt] {$1$};
\filldraw[draw=ink,fill=ink] (f) circle[radius=1.25pt] node[right,yshift=5pt,inner sep=3pt] {$\sqrt3$};
\filldraw[draw=ink,fill=ink] (g) circle[radius=1.25pt] node[above,inner sep=3pt] {$3$};
\filldraw[draw=ink,fill=white] (h) circle[radius=1.25pt] node[above,inner sep=4pt] {$\infty$};
\end{scope}
\begin{scope}[shift={(11.05cm,-.20cm)},x=1.85cm,y=1.85cm]
\draw[ink!55,densely dotted] (0,0) circle[radius=1.85cm];
\def\geodesics{(-1,0) arc[start angle=-90,end angle=-30,radius=2.136196cm]
                         arc[start angle=-150,end angle=-90,radius=2.136196cm]}
\foreach \ys/\shade in {1/sea,-1/sand}{
  \begin{scope}[yscale=\ys]
  \fill[\shade] \geodesics -- cycle;
  \draw[ink,semithick] \geodesics;
  \node at (-.55,.22) {$a$}; \node at (.55,.22) {$b$};
  \fill[ink] (0,.577350) circle[radius=1.3pt];
  \node at (0,.74) {$s=0$};
  \end{scope}
}
\draw[ink,semithick] (-1,0)--(1,0);
\draw[period,thick,densely dashed] (0,-.577350)--(0,.577350)
  node[pos=.72,right,text=period,inner sep=2pt] {$t$};
\draw[ink,fill=white] (-1,0) circle[radius=1.3pt] node[left] {$s=1$};
\draw[ink,fill=white] (1,0) circle[radius=1.3pt] node[right] {$s=\infty$};
\end{scope}
\fill[sea] (4.30,-2.81) rectangle +(0.38,0.16);
\node[right] at (4.75,-2.73) {$\mathrm{Im}\,s>0$};
\fill[sand] (7.15,-2.81) rectangle +(0.38,0.16);
\node[right] at (7.60,-2.73) {$\mathrm{Im}\,s<0$};
\end{tikzpicture}%
}
\caption{The flat hexagon on $X_0(12)$ (left) and the hyperbolic double on $X_0(3)$ (right).}
\label{fig:flat_hexagon}
\end{figure}

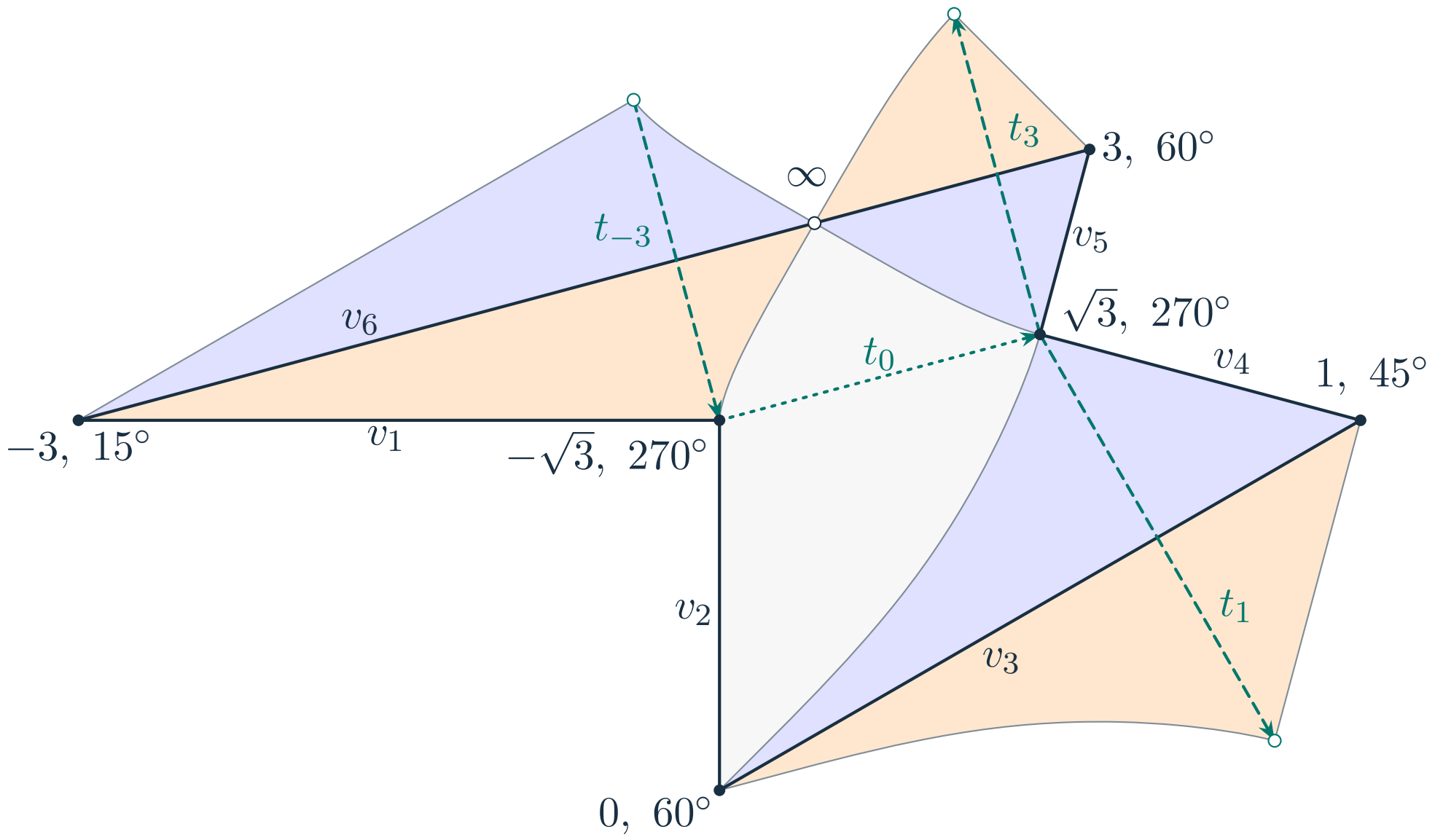
\begin{figure}[htbp]
\centering
\begin{tikzpicture}[x=.445\linewidth,y=.445\linewidth,line join=round,line cap=round,
  every node/.style={font=\small,text=ink,inner sep=1.4pt},
  ray/.style={-{Stealth[length=5pt]},period,thick,densely dashed},
  tri/.style={draw=ink!55,line width=.4pt}]
\def\A{(0,0)} \def\B{(1,0)} \def\C{(1,-.577350)}
\def\D{(2,0)} \def\E{(1.5,.133975)} \def\F{(1.577350,.422650)}
\def\M{(1.148222,.307665)}
\def\edgebh{%
  .. controls (1.000251,0.008653) and (1.002152,0.017167) .. (1.004259,0.025529)
  .. controls (1.006686,0.034822) and (1.009719,0.043946) .. (1.013057,0.052947)
  .. controls (1.016477,0.062149) and (1.020234,0.071222) .. (1.024194,0.080203)
  .. controls (1.027905,0.088613) and (1.031798,0.096943) .. (1.035813,0.105213)
  .. controls (1.069970,0.174480) and (1.109938,0.240649) .. (1.148222,0.307665)
}
\def\edgefh{%
  .. controls (1.491513,0.136292) and (1.483120,0.138941) .. (1.474775,0.141721)
  .. controls (1.373987,0.175939) and (1.282146,0.230932) .. (1.190151,0.283465)
  .. controls (1.176171,0.291526) and (1.162197,0.299597) .. (1.148222,0.307665)
}
\def\edgedf{%
  .. controls (1.117794,-0.458625) and (1.240602,-0.342704) .. (1.334932,-0.203577)
  .. controls (1.346256,-0.186993) and (1.357203,-0.170151) .. (1.367763,-0.153071)
  .. controls (1.380748,-0.132067) and (1.393149,-0.110702) .. (1.404962,-0.089017)
  .. controls (1.419466,-0.062388) and (1.433091,-0.035280) .. (1.445790,-0.007744)
  .. controls (1.466777,0.038284) and (1.486097,0.085275) .. (1.500000,0.133975)
}
\def\leftface{\B \edgebh -- \A -- cycle}
\def\topface{\E \edgefh -- \F -- cycle}
\def\rightface{\C \edgedf -- \D -- cycle}
\path[fill=gray!6] \A--\B--\C--\D--\E--\F--cycle;
\path[tri,fill=orange!19] \leftface;
\path[tri,fill=blue!12] \topface;
\path[tri,fill=blue!12] \rightface;
\begin{scope}[rotate=15,yscale=-1,rotate=-15]
  \path[tri,fill=blue!12] \leftface;
  \path[tri,fill=orange!19] \topface;
  \coordinate (Br) at (1,0); \coordinate (Er6) at (1.5,.133975);
\end{scope}
\begin{scope}[shift={(2,0)},rotate=30,yscale=-1,rotate=-30,shift={(-2,0)}]
  \path[tri,fill=orange!19] \rightface;
  \coordinate (Er3) at (1.5,.133975);
\end{scope}
\draw[ink,thick] \A--\B--\C--\D--\E--\F--cycle;
\draw[period,thick,dotted,-{Stealth[length=5pt]}]
  \B -- node[midway,above,text=period] {$t_0$} \E;
\draw[ray] (Br)--\B;
\draw[ray] \E--(Er3);
\draw[ray] \E--(Er6);
\foreach \P in {Br,Er3,Er6}
  \filldraw[fill=white,draw=period] (\P) circle[radius=1.6pt];
\foreach \P in {\A,\B,\C,\D,\E,\F}
  \fill[ink] \P circle[radius=1.5pt];
\filldraw[fill=white,draw=ink] \M circle[radius=1.6pt];
\node[below,yshift=-1pt] at (0,0) {$-3,\ 15^\circ$};
\node[below left,xshift=-1pt,yshift=-1pt] at (1,0) {$-\sqrt3,\ 270^\circ$};
\node[below left] at (1,-.577350) {$0,\ 60^\circ$};
\node[above,xshift=3pt,yshift=5pt] at (2,0) {$1,\ 45^\circ$};
\node[right] at (1.523,.171) {$\sqrt3,\ 270^\circ$};
\node[right,xshift=1.5pt] at (1.577350,.422650) {$3,\ 60^\circ$};
\node[above,xshift=-2pt,yshift=8pt] at (1.148222,.307665) {$\infty$};
\node[below] at (.48,0) {$v_1$};
\node[left] at (1,-.30) {$v_2$};
\node[below right] at (1.40,-.34641) {$v_3$};
\node[above,yshift=1.5pt] at (1.80,.05359) {$v_4$};
\node[right] at (1.54,.282) {$v_5$};
\node[above,yshift=1pt] at (.44,.118) {$v_6$};
\node[left,text=period] at (.906,.294) {$t_{-3}$};
\node[right,text=period] at (1.44,.453) {$t_3$};
\node[right,text=period] at (1.77,-.29) {$t_1$};
\end{tikzpicture}
\par
{\small
\[
\begin{gathered}
  t_{-3}=(1-\zeta_{12})v_1,\qquad t_1=(\zeta_{12}^3-1)v_4,\qquad
  t_3=(1-\zeta_{12}^{-4})v_5,\\
  t_0=v_2+v_3+v_4=-(v_5+v_6+v_1).
\end{gathered}
\]
}
\caption{The edge vectors $v_j$ and periods $t_i$. The vertex labels give the $x$-coordinates and interior angles.}
\label{fig:hexagon_dimensions}
\end{figure}

\begin{thm}\label{T:Hexagon}
The orbit closure in $\cQ(1^{12}, -1^4)$ contains the double of the hexagon shown on the left in Figure~\ref{fig:flat_hexagon} whose edges, as complex numbers, are given after Figure \ref{fig:hexagon_dimensions}.
\end{thm}

We will continue the notation of the previous section.

\begin{lem}
The modular curve $X_0(12)$ can be identified with $\bP^1$ with cusps and zeros of $\omega$ occurring at $(-3, -\sqrt{3}, -1, 0, 1, \sqrt{3}, 3, \infty)$. Under this identification, 
\[
\omega^6 =
\frac{(x^2-3)^6\,(dx)^{12}}
     {(x+3)^{11}(x-1)^9\,x^8(x-3)^8}.
\]
\end{lem}
\begin{proof}
On $\bP^1 = X_0(3)$, put the elliptic point $b$ at $\infty$ and the two cusps at $0$ and $1$. Then $X_0(6) \ra X_0(3)$ is a degree three map between spheres that is totally ramified at $\infty$, and hence a cubic polynomial, and with ramification profile $(2,1)$ at the cusps. The map is therefore 
\[ x^2(3-2x) = 3x^2 - 2x^3 = 1 -(2x+1)(x-1)^2\]
In these coordinates, the cusps of $X_0(6)$ are $\{0, 3/2\}$ and $\{1, -1/2\}$. Use the M\"obius transformation $\frac{3x}{1-x}$ to move $1$ to $\infty$ while fixing $0$. The preimage of $b$ is now at $3$ and the other cusps have been sent to $\{9, 1\}$. The map $X_0(12) \ra X_0(6)$ is a degree $2$ map that is ramified over the cusps that moved to $0$ and $\infty$. We may take it be given by the map $x^2$. The pole orders can be computed using the pole orders of the twisted quadratic differentials $\eta_m$ on $X_0(4)$, which are classical.
\end{proof}

This shows that $\omega$ is the double of a hexagon. The vertices correspond to the points on the real line $\left(-3,-\sqrt{3},0,1,\sqrt{3},3\right)$. The corresponding angles are $\frac{\pi}{12}\left(1,18,4,3,18,4\right)$. We will now work out the side lengths of the hexagon.

We first recall that $X$ is the holonomy cover of $(Y, \omega)$ and that $Z$ is the Galois closure of $X \ra X(3)$. In particular, $K$ acts on $Z$ so that $Z/(H \cap K) = X$ and $Z/K = X(3)$. Since $X(12) \ra X(3)$ is the Galois closure of $Y \ra X(3)$, it follows that $Z$ maps to $Y$ giving us the commutative squares in Figure~\ref{fig:modular_covers}. In the sequel, let $C_n$ be the cyclic group of order $n$. 

\begin{lem}\label{L:TriangulationOfZ}
The cover $Z \ra X_0(3)$ is Galois with Galois group $J := K \times C_3$.
\end{lem}
\begin{proof}
Write $A,B,C$ for the function fields of $X_0(3), X(3), X_0(12)$ punctured at the elliptic point $b$ of $X_0(3)$ and its preimages. We will use $X$ and $Z$ in this proof to refer both to the spaces (punctured at preimages of $b$) and their function fields. For a field extension $K/L$ we will write $\Gal(K/L)$ for the group of field automorphisms of $K$ that act trivially on $L$, whether or not the extension is Galois. We have the exact sequence
\[ 0 \ra \Gal(Z/B) \ra \Gal(Z/A) \ra \Gal(B/A). \]
Since $Z/B$ and $B/A$ are Galois, it follows that $Z/A$ is Galois if and only if this sequence is short exact, i.e. if the final map is surjective. 

We begin by showing that any element of $\Gal(B/A)$ lifts to an element of $\Gal(X/C)$. To see this, we consider
\[ 0 \ra \Gal(X/B) \cap \Gal(X/C) \ra \Gal(X/C) \ra \Gal(B/A)\]
But the kernel is exactly $\Gal(X/BC)$ where $BC$ is the compositum. Since $\Gal(B/A)$ is $C_3$, the final arrow is either trivial or surjective. Triviality is equivalent to $C = BC$, i.e. $B \subseteq C$. But this would imply that there is a degree $2$ map $X_0(12) \ra X(3)$ that is unramified over the preimage of the elliptic point $b$, and so $\Gamma_0(12) \subseteq \Gamma(3)$, which is not the case. 

Lift the element of $\Gal(X/C)$ that we constructed to an automorphism of the algebraic closure $D$ of $A$. By assumption this automorphism fixes the fields $B$ and $X$ and hence fixes the Galois closure of $B/A$, which is $Z$. So the automorphism restricts to an element of $\Gal(Z/C) \subseteq \Gal(Z/A)$ whose image is the desired element of $\Gal(B/A)$. This shows surjectivity and establishes that $Z/A$ is Galois and we have the short exact sequence
\[ 0 \ra K \ra J \ra C_3 \ra 0. \]
Since the restriction of the final arrow to the order $48$ subgroup $\Gal(Z/C) \allowbreak\subseteq J$ is a surjection we see that the sequence splits, by taking the Sylow three subgroup of $\Gal(Z/C)$. 

But we will do better. Notice that $X(12)/A$ is Galois with Galois group $\Gamma(12)/\Gamma_0(3) \cong \mathrm{SL}(\bZ/4) \times C_3$. Since $Z \ra X(12)$ is a holonomy double cover, $J$ is $C_2$-central extension of $\mathrm{SL}(\bZ/4) \times C_3$.  The preimage of $C_3$ is normal and so is its Sylow $3$-subgroup, which is a lift of $C_3$ to $J$. The preimage of $\mathrm{SL}(2, \bZ/4)$ is $K$. So $J$ is generated by the normal subgroups $K$ and $C_3$ and hence $J  = K \times C_3$, as desired. 
\end{proof}

Note that $K$ acts $\bC$-linearly on $\bH = \bR^4 = V$. We will identify $K$ with its image in $U(2, \bC)$ and specify that $H$ is the point stabilizer of $1 \in \bH$. It follows that $K \cap H = \langle \mathrm{diag}(1, i) \rangle$ and the deck group $C_{12}$ of the $X \ra X_0(12)$ has its $2$-torsion subgroup lift to $\langle \mathrm{diag}(i,i) \rangle$. Having made these determinations it follows that the $3$-torsion subgroup lifts to $\langle \mathrm{diag}(\zeta_3, \zeta_3) \rangle$. Let $W = \bC^2$ be the corresponding $J$-representation. It follows that $\omega$ lifts to an element of $H^1(Z, \Sigma_Z; \bC)[W]$. 

In the right panel of Figure~\ref{fig:flat_hexagon}, let $t$ be the dashed vertical geodesic on $X_0(3)$ joining the two vertices labeled $s=0$. The preimages on $Z$, with $\Sigma_Z$ being the zeros of $\omega$, i.e. the preimages of the endpoints of $t$, are $\bZ[J] \cdot t \subseteq C_1(Z, \Sigma_Z)$. Let $S_1$ and $S_2$ be stabilizers in $J$ of lifts of the other two vertices. Set $r_i := \sum_{g \in S_i} g$. Since the complement of this orbit of $t$ is a union of disks whose boundaries are $\bZ[J] \cdot r_i$ for $i \in \{1, 2\}$, it follows that $H_1(Z, \Sigma_Z; \bZ) = \bZ[J]/\left(\bZ[J] r_1 + \bZ[J] r_2 \right)$.

\begin{lem}\label{L:Periods}
The $\omega$-periods of preimages of $t$ on $Z$ are up to multiplication by $\langle \zeta_{12} \rangle$ in $\{1, \frac{1+i}{2}\}$. 
\end{lem}
\begin{proof}
An $H$-invariant element of $H^1(Z, \Sigma_Z; \bZ)$ is therefore given as a map $f: J \ra \bZ$ so that $f(hg) = f(g)$ and $\sum_{k \in S_i} f(gk) = 0$ for all $g \in G$, $h \in H$, and $i \in \{1,2\}$. Let $\langle \cdot, \cdot \rangle$ be the inner product on $\bR^4$ that is invariant under $F_4$. The $W$-isotypic component of $\mathrm{Hom}(\bC[J], \bC)$ is spanned by functions of the form $f(g) = \langle v, g \cdot w \rangle$ for some fixed choice of $v, w \in W$. $H$-invariance implies that $h \cdot v = v$ for all $h \in H$. Note that $S_\infty$ and $H \cap K$ are distinct commuting cyclic groups of order $4$ with generators with eigenvalues $(1, i)$. It follows that if $\langle g^{-1} v, r_\infty w \rangle = 0$ for all $g \in G$, then $w \in V^H$. If $\rho: K \times C_3 \ra U(2, \bC)$ is the homomorphism associated to $W$, then it follows that $f(g) = \rho(g)_{11}$, i.e. the top left entry in the matrix $\rho(g)$. Since $K \times C_3$ has finitely many, namely $288$, entries, one straightforward computation shows that $\rho(g)_{11}$ is up to multiplication by $\langle \zeta_{12} \rangle$ in $\{1, \frac{1+i}{2}\}$.
\end{proof}

Let $v_1,\ldots,v_6$ be the edge vectors of the hexagon in cyclic order, with $v_1$ directed from $x=-3$ to $x=-\sqrt{3}$. Figure~\ref{fig:hexagon_dimensions} expresses the periods $t_{-3},t_0,t_1,t_3$ of lifts of $t$ in terms of these vectors.

Normalize these equations so that $t_1 = 1$. Since each period of $t_i$ is uniquely determined by the angle it makes with the horizontal by Lemma \ref{L:Periods}, this determines $t_{\pm   3}$ and $t_0$ and allows us to solve for $v_4, v_5, v_6, v_1$. Let $u_2$ and $u_3$ be unit vectors in the direction of $v_2$ and $v_3$. Since this forms a basis of $\bR^2$, there is a unique solution to $r_1 u_1 + r_2 u_2 = -(v_4 + v_5 + v_6 + v_1)$.

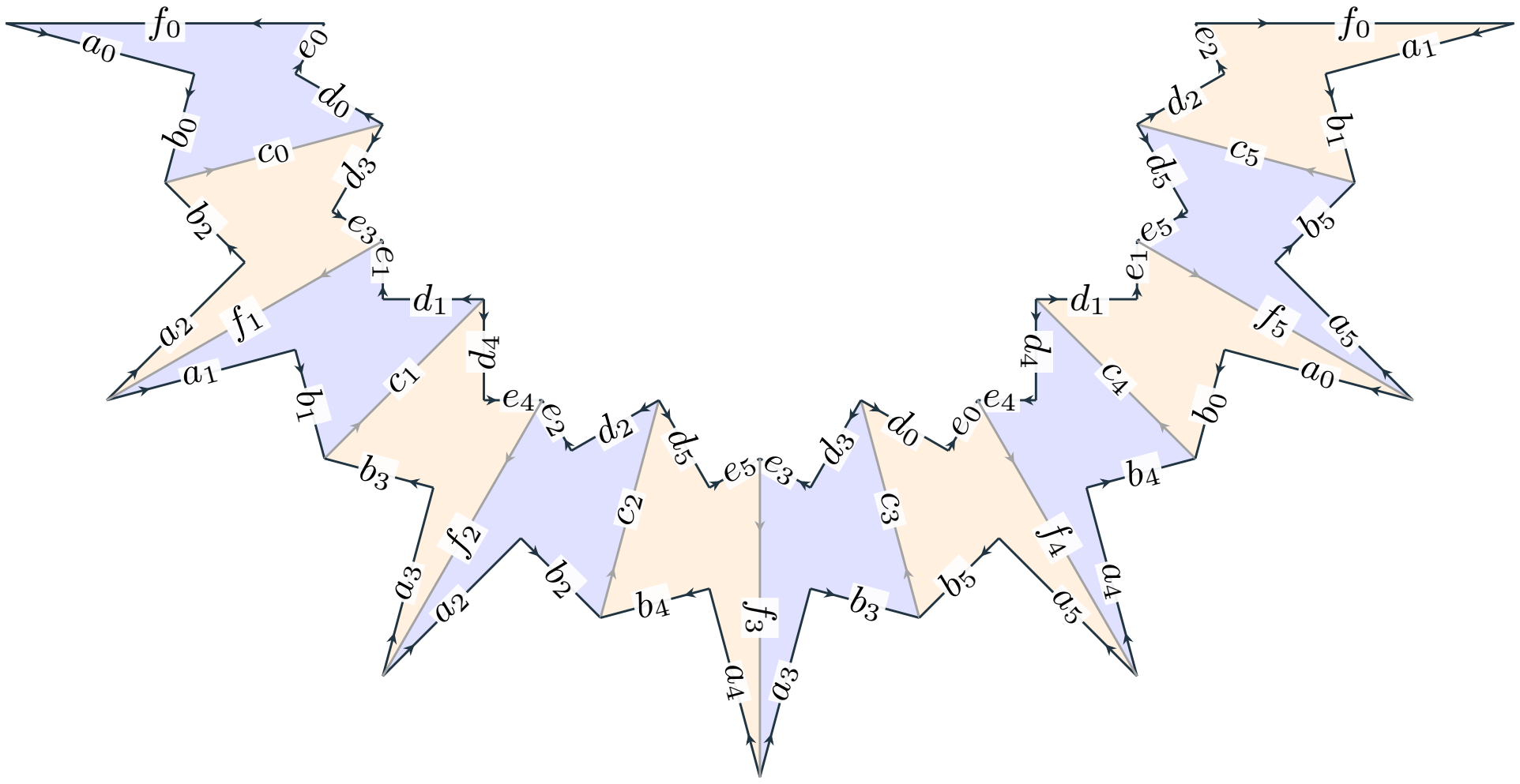
\begin{figure}[htbp]
\centering
\begin{tikzpicture}[x=.125\linewidth,y=.125\linewidth,font=\small,line join=round,
  side/.style={draw=rim,line width=.55pt,
    postaction={decorate},decoration={markings,
      mark=at position .23 with {\arrow{Stealth[length=2.6pt,width=2.5pt]}}}},
  seam/.style={side,draw=gray!72},
  tag/.style={sloped,allow upside down=false,inner sep=.45pt,
    fill=white,fill opacity=.93,text opacity=1,font=\scriptsize}]
\foreach \j in {0,...,5}{
  \foreach \pm/\k/\shade in {1/\j/blue,-1/{\j+2}/orange}{
    \begin{scope}[rotate={30*(\k)-15},yscale=\pm,
                  shift={({-2-sqrt(3)},-1)}]
    \coordinate (A) at (0,0);
    \coordinate (B) at (1,0);
    \coordinate (C) at (1,{-1/sqrt(3)});
    \coordinate (D) at (2,0);
    \coordinate (E) at (1.5,{1-sqrt(3)/2});
    \coordinate (F) at ({1+1/sqrt(3)},{1-1/sqrt(3)});
    \begin{scope}[on background layer]
    \fill[\shade!12] (A)--(B)--(C)--(D)--(E)--(F)--cycle;
    \end{scope}
    \foreach \p/\q/\letter/\h/\labelpos in
        {A/B/a/0/.50,B/C/b/0/.52,C/D/c/2/.50,
         D/E/d/5/.52,E/F/e/5/.61,F/A/f/1/.50}{
      \pgfmathtruncatemacro{\idx}{mod(\pm==1 ? \j : \j+2-\h+12,6)}
      \def\showedge{1}\def\look{side}
      \ifnum\h=2 \def\look{seam}\ifnum\pm=-1 \def\showedge{0}\fi\fi
      \ifnum\h=1 \ifnum\pm=1 \ifnum\j>0 \def\look{seam}\fi
                      \else \ifnum\j<5 \def\showedge{0}\fi\fi\fi
      \ifnum\showedge=1
        \draw[reset cm,\look] (\p)--(\q) node[tag,pos=\labelpos] {$\letter_{\idx}$};
      \fi
    }
    \end{scope}
  }
}
\end{tikzpicture}
\par\medskip
\begin{minipage}{.97\linewidth}
\small
\setlength{\belowdisplayskip}{5pt}
\setlength{\belowdisplayshortskip}{5pt}
Each label denotes the oriented period of the lift from the blue tile.
For each letter $x$, extend the indices by $x_{j+6}=-x_j$. The $F_4$ equations are
\[
\begin{aligned}
  a_4&=a_2-a_0, & a_5&=a_3-a_1,\\
  d_j&=a_{j+3}-a_{j+2} &&(0\le j\le5),\\
  -e_j-f_j&=2a_j+a_{j+3}-a_{j+2} &&(j=2,3,4,5),\\
  -e_{j-5}-f_{j-1}&=2a_j+a_{j-3}-a_{j-2} &&(j=0,1,4,5).
\end{aligned}
\]
The Teichm\"uller curve also satisfies
\[
  2a_1=\sqrt3\,a_0+a_3,\qquad 2a_2=a_0+\sqrt3\,a_3.
\]
\end{minipage}
\caption{Partial unfolding on $Y$ by direct (blue) and reflected (orange) copies of the hexagon. Glue equally labeled boundary edges arrow to arrow.}
\label{fig:partial_unfolding}
\end{figure}

\begin{samepage}
Rescaling so that $v_1$ is horizontal and all periods lie in $\bZ[\sqrt{3}, i]$ gives
\[
  (v_1,v_2,v_3)=(6,\; -2\sqrt{3}\,i,\; 6+2\sqrt{3}\,i),
\]
\[
  (v_4,v_5,v_6)=(-3+(6-3\sqrt{3})i,\;
  (2\sqrt{3}-3)+\sqrt{3}\,i,\;
  -(6+2\sqrt{3})+(2\sqrt{3}-6)i).
\]
\end{samepage}
We can now determine a surface in the $F_4$ locus and the equations that cut this locus out. Specifically, given a basis of periods for $H^1(X, \Sigma; \bZ)$ any (nonzero) period determines all others by the equations we worked out for the edge vectors of the hexagon. These period relations are a codimension $V$ one subset of $H_1(X, \Sigma; K)$ where $K = \bQ(\sqrt{3}, i)$ that vanish when evaluated on $\omega$. Let $V_k$ be the intersection of $V$ with $H_1(X, \Sigma; k)$. Then the Teichm\"uller curve generated by $(X, \omega)$ is defined by the equations in $V_{\bQ(\sqrt{3})}$ and the ambient rank $2$ rel $0$ that we constructed is defined by the equation in $V_\bQ$. Figure~\ref{fig:partial_unfolding} shows the partial unfolding of the hexagon on $Y$ and the equations computed in this way.

\FloatBarrier

\bibliography{mybib}{}
\bibliographystyle{amsalpha}

\end{document}